%% file: MartelliNotes.tex
\documentclass{amsart}

\usepackage{etoolbox}
\apptocmd{\sloppy}{\hbadness 10000\relax}{}{}

\usepackage{hyperref,amsmath,amsfonts,amsthm,amssymb,graphicx,tikz,tikz-cd,url,mathtools,cleveref}
\usepackage[all,2cell,ps]{xy}

\usetikzlibrary{patterns,patterns.meta,calc,decorations.markings}

\theoremstyle{plain}
\newtheorem{thm}{Theorem}

\newtheorem{prop}[thm]{Proposition}

\newtheorem{cor}[thm]{Corollary}

\newtheorem{prob}[thm]{Problem}

\theoremstyle{definition}

\newtheorem{ex}[thm]{Example}

\newtheorem{rem}[thm]{Remark}

\theoremstyle{remark}

\newcommand{\bbC}{\mathbb{C}}

\newcommand{\bbE}{\mathbb{E}}

\newcommand{\bbH}{\mathbb{H}}

\newcommand{\bbN}{\mathbb{N}}

\newcommand{\bbP}{\mathbb{P}}
\newcommand{\bbQ}{\mathbb{Q}}
\newcommand{\bbR}{\mathbb{R}}
\newcommand{\bbS}{\mathbb{S}}

\newcommand{\bbZ}{\mathbb{Z}}

\newcommand{\calC}{\mathcal{C}}

\newcommand{\calF}{\mathcal{F}}

\newcommand{\calK}{\mathcal{K}}

\newcommand{\calO}{\mathcal{O}}
\newcommand{\calP}{\mathcal{P}}

\newcommand{\calS}{\mathcal{S}}

\newcommand{\al}{\alpha}
\newcommand{\gam}{\gamma}
\newcommand{\Gam}{\Gamma}

\newcommand{\de}{\delta}
\newcommand{\Del}{\Delta}

\newcommand{\lam}{\lambda}
\newcommand{\Lam}{\Lambda}

\DeclareMathOperator{\T}{T}

\DeclareMathOperator{\Orth}{O}

\DeclareMathOperator{\SL}{SL}
\DeclareMathOperator{\PSL}{PSL}

\DeclareMathOperator{\Id}{Id}

\DeclareMathOperator{\Isom}{Isom}
\DeclareMathOperator{\Aut}{Aut}
\DeclareMathOperator{\Inn}{Inn}
\DeclareMathOperator{\Out}{Out}

\newcommand{\bs}{\backslash}

\newcommand{\lra}{\longrightarrow}

\newcommand{\ssm}{\smallsetminus}

\newcommand{\conj}{\overline}
\newcommand{\wh}{\widehat}
\newcommand{\wt}{\widetilde}

\newenvironment{pf}{\begin{proof}}{\end{proof}}

\allowdisplaybreaks

\usetikzlibrary{arrows}

\title[Fibering and pseudo-Anosovs in higher dimensions]{Fibering and pseudo-Anosov homeomorphisms in higher dimensions}
\author{Matthew Stover}
\address{CUNY Graduate Center, 365 Fifth Avenue, New York, NY 10016}
\email{mstover@gc.cuny.edu}
\date{\today}

\begin{document}

\begin{abstract}
This article introduces recent work of Bruno Martelli and collaborators centered around the first hyperbolic $5$-manifolds known to fiber over the circle. On the one hand, this brings an important part of the Thurstonian program for studying hyperbolic $3$-manifolds to higher dimensions with two different beautiful and elegant constructions. On the other hand, analysis of the fibers from the point of view of each construction led to the resolution of several important problems in geometric group theory.
\end{abstract}

\maketitle

Throughout this article, a \emph{hyperbolic $n$-manifold} will mean a connected, $n$-dimensional manifold $M$ admitting a complete Riemannian metric of constant sectional curvature $-1$. Equivalently, $M$ can be realized as the quotient $\Gam \bs \bbH^n$ of the hyperboloid
	\[
	\bbH^n \coloneqq \left\{(x_0, \dots, x_n) \in \bbR^{n+1}\ :\ -x_0^2 + x_1^2 + \cdots + x_n^2 = -1, x_0 > 0\right\}
	\]
by a discrete and torsion-free subgroup of the group $\Orth^+(n,1)$ of linear transformations preserving $\bbH^n$. Among constant curvature manifolds, the hyperbolic ones are the most mysterious from many basic perspectives, especially in higher dimensions. One goal of this survey is to discuss the following theorem, first proved by Italiano, Martelli, and Migliorini \cite[Thm.\ 1]{IMM}, then proved a second time by Martelli by a different argument \cite[Thm.\ 6]{MpA}.

\begin{thm}[Fibered hyperbolic $5$-manifolds]\label{thm:FiberThm}
There are cusped, finite-volume hyperbolic $5$-manifolds that fiber over the circle.
\end{thm}

\Cref{sec:Circle,sec:Surfaces,sec:3D,sec:Coxeter,sec:Fiber5} describe the history around, context for, and proofs of \Cref{thm:FiberThm}. Beyond being a remarkable result in its own right, this construction led to a number of other extremely important discoveries of independent interest. \Cref{sec:Hyperbolic,sec:CAT0} are dedicated to describing these applications, and contain all the definitions and background required to understand the statements that now follow.

The first two, derived from the original proof of \Cref{thm:FiberThm} as \cite[Cor.\ 2 \& 3]{IMM}, resolved two important long-standing open problems in geometric group theory. One indication of their stature is that they were posed together as the very first problem in Bestvina's `Questions in Geometric Group Theory' \cite[Q.\ 1.1]{BestvinaProbs}, a source of great inspiration for progress in the subject for over $25$ years.

\begin{cor}[Nonhyperbolic subgroups]\label{cor:NonHyp}
There is a Gromov hyperbolic group $G$ and a subgroup $H < G$ so that $H$ admits a finite $K(H,1)$ but is not a hyperbolic group.
\end{cor}

\begin{cor}[No Baumslag--Solitar subgroups but not hyperbolic]\label{cor:BS}
There is a group $H$ admitting a finite $K(H, 1)$ that is not hyperbolic and contains no Baumslag--Solitar subgroups.
\end{cor}

Martelli's second proof led to new developments \cite[Cor.\ 3]{MpA}, answering a question of Gromov \cite[6.B3]{GromovInv} that was open for over 3 decades.

\begin{thm}[Gromov's flat closing problem]\label{thm:Flat}
There is a $\mathrm{CAT}(0)$ space $\wt{Y}$ containing flat planes and a discrete subgroup $\Gam \le \Isom(\wt{Y})$ acting properly and freely on $\wt{Y}$ so that $\Gam \bs \wt{Y}$ is compact and $\Gam$ contains no subgroup isomorphic to $\bbZ^2$.
\end{thm}

\Cref{sec:Fiber5} also focuses on a facet of Martelli's proof of \Cref{thm:FiberThm} that will hopefully be the beginning of a long, interesting direction for the study of higher-dimensional hyperbolic manifolds: the construction of a $4$-manifold admitting a pseudo-Anosov homeomorphism with hyperbolic mapping torus \cite[Thm.\ 6]{MpA}.

\begin{thm}[A four-dimensional pseudo-Anosov]
There is a hyperbolic $5$-manifold fibered over $\bbS^1$ induced by a pseudo-Anosov homeomorphism of a $4$-manifold. That is, there is a $4$-manifold $N$ with boundary so that:
	\begin{itemize}
	\item[$\star$] There is a flat cone structure on the space $\conj{N}$ obtained by collapsing boundary components to `cusp points', having only even-dimensional singular strata, that is locally $\mathrm{CAT}(0)$ away from the cusp points.
	\item[$\star$] There are orthogonal stable and unstable geodesic foliations $\calF^s$ and $\calF^u$ of $\conj{N}$ minus its cusp points.
	\item[$\star$] There is a homeomorphism $\varphi$ of $\conj{N}$ preserving the foliations, stretching the leaves of $\calF^u$ by some factor $\lam > 1$, and contracting the leaves of $\calF^s$ by $1/\lam$.
	\item[$\star$] The interior of the mapping torus $N_\varphi$ is PL homeomorphic to a complete hyperbolic $5$-manifold of finite volume.
	\end{itemize}
\end{thm}

This definition of a pseudo-Anosov homeomorphism generalizes one of the well-known definitions for surfaces; see \Cref{sec:3D}. Hopefully this example is one of many more to come.

\section{A circle of ideas}\label{sec:Circle}

One of the fundamental problems at the interface of geometry and topology is to classify compact manifolds, possibly with boundary, up to a natural equivalence relation like diffeomorphism or homeomorphism. While, as described below, this is a reasonable ask in dimensions three and below, this broad and coarse of a project is quantifiably hopeless in dimensions four and above. Even better for facilitating the interaction between the geometry and topology of the manifold is the presence of a geometric structure, like a complete Riemannian metric with natural properties. The gold standard here will be a complete metric of \emph{constant sectional curvature}, meaning the manifold is a quotient of the sphere $\bbS^n$, Euclidean space $\bbE^n$, or hyperbolic space $\bbH^n$ by a discrete group of isometries that acts freely and properly discontinuously by deck transformations.

The spherical and Euclidean cases are classically well-understood and taught in many graduate differential topology classes: spherical $n$-manifolds arise from certain finite subgroups of the orthogonal group $\Orth(n+1)$, whose study and classification date back to Jordan \cite{Jordan}, and closed (i.e., compact, boundaryless) Euclidean $n$-manifolds are finitely covered by tori by the Bieberbach theorems \cite{Bieberbach1, Bieberbach2}. One take on why classifying spherical and Euclidean manifolds ends up being far simpler than the hyperbolic case is that the group $\Gam$ contains an abelian subgroup of index depending only on the dimension $n$ \cite[\S 4.4]{Mbook}, whereas all nontrivial abelian subgroups of fundamental groups of closed hyperbolic manifolds are infinite cyclic and infinite index \cite[\S 4.2.1]{Mbook}.

In dimension one, the classification problem is straightforward. There are but only the circle $\bbS^1$ and the unit intervals $[0,1]$, $[0,1)$, and $(0,1)$. Each naturally has a Riemannian metric locally isometric to Euclidean length on the real line. As the unique compact, connected $1$-manifold without boundary, the circle plays a special role in how geometers and topologists go about studying an arbitrary connected manifold $M$. Maps from the circle to $M$ lead to the fundamental group $\pi_1(M)$, and homotopy classes of maps from $M$ to the circle are parametrized by the cohomology group $H^1(M; \bbZ)$. These invariants are far from the end of the story.

\begin{figure}[ht]
\centering
    \scalebox{.7}{\input{circle_bundle_diagram}}
\caption{The M\"obius band $M$ as a bundle over the core circle with fiber $[-1,1]$.}\label{fig:Mobius}
\end{figure}
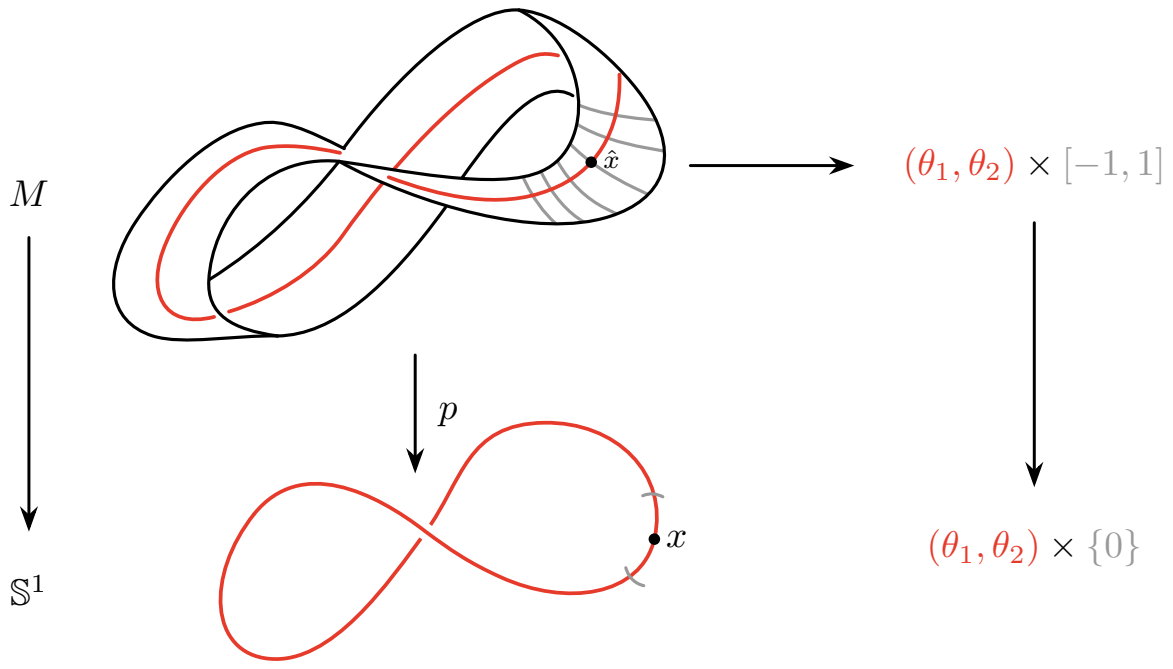

For reasons that are simultaneously intellectual, pedagogical, and aesthetic, one might then seek an inductive scheme by which manifolds can be classified using a mastery of lower dimensions. One basic way this strategy could be successful is through \emph{fibrations}. A manifold $M$ is a fiber bundle over a base manifold $B$ with fiber $F$ when there is a continuous surjection $p : M \to B$ so that, for all $x \in B$, there is an open neighborhood $U$ of $x$ and a homeomorphism between $p^{-1}(U)$ and $U \times F$ that commutes with projection onto $U$. See \Cref{fig:Mobius}.

\begin{prob}\label{prob:ConstructNew}
Construct new and interesting $n$-manifolds using fibrations over $\bbS^1$.
\end{prob}

As described later in this article, a crucial component of attacking \Cref{prob:ConstructNew} is understanding automorphisms of $(n-1)$-manifolds and their fundamental groups, which is an interesting problem in and of itself. This has been particularly successful within Thurston's program for studying $3$-manifolds fibering over $\bbS^1$ and their geometric structures, which shares a particularly deep connection with mapping class groups of surfaces. All this said, one should not become so absorbed with the inductive proposal that one misses the opportunity to look backwards and learn from the fiber itself. Manifold geography in dimensions $4$ and higher is sufficiently robust and diverse that fibrations in dimension five and higher could have interesting fibers that were yet to have been discovered in nature.

\begin{prob}\label{prob:NewFibers}
Study the fibers of fibrations of higher-dimensional manifolds over $\bbS^1$. What new and interesting phenomena do they exhibit?
\end{prob}

Martelli and collaborators give strong evidence that there is much to be learned from this, especially for the special but hugely important case of hyperbolic manifolds.

\section{Scratching the surfaces}\label{sec:Surfaces}

The notion that one can classify manifolds through fibrations falls quite flat in dimension two. Through other methods like analysis of triangulations, there is a very direct and satisfying classification of compact $2$-manifolds that is covered in many graduate algebraic topology classes. The closed manifolds are the orientable surfaces of genus $g$ or a connected sum of some number of copies of the real projective plane $\bbR \bbP^2$. To obtain the compact manifolds with boundary, remove disjoint open disks from those.

\begin{figure}
\centering
    \scalebox{.7}{\input{klein_bottle_gluing}}
\caption{Fibering the Klein bottle over $\bbS^1$}\label{fig:KleinFiber}
\end{figure}
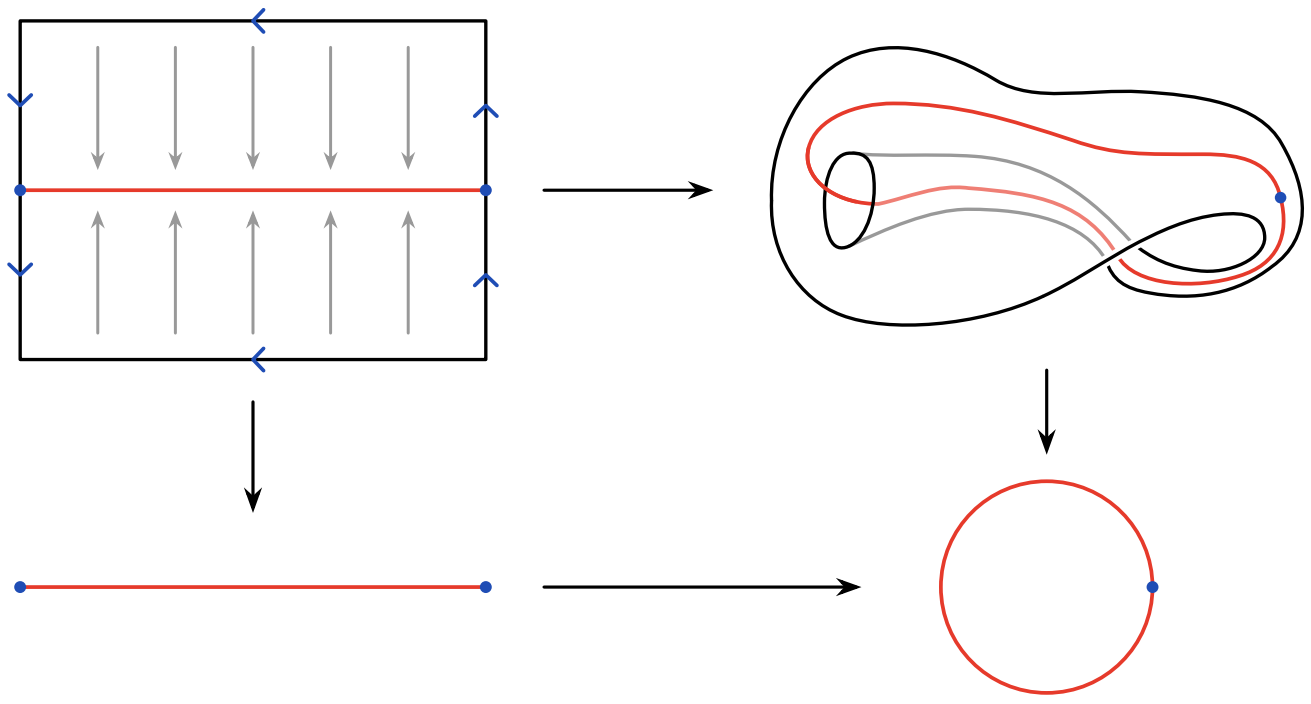

If a closed $2$-manifold $M$ is a nontrivial fiber bundle, then it is a circle bundle over the circle, since the circle is the only choice for both base and fiber. The torus $\bbS^1 \times \bbS^1$ is certainly a fine example. There is also the Klein bottle $\bbS^1 \tilde{\times} \bbS^1$, with fibration over $\bbS^1$ indicated in \Cref{fig:KleinFiber}. Allowing boundary, there is the cylinder and M\"obius band. Alas, this is it.

\begin{thm}[Two-dimensional fibrations]\label{thm:2Dfibrations}
The torus and the Klein bottle are the only compact surfaces without boundary that fiber over the circle.
\end{thm}

Two standard proofs each provide different insight about higher-dimensional fibrations.

\begin{pf}[Topological proof]
The Euler characteristic $\chi$ is multiplicative in fibrations, and $\chi(\bbS^1) = 0$, hence a fibered $2$-manifold has Euler characteristic zero. On the other hand, the surface of genus $g$ has Euler characteristic $2(1-g)$ and a connected sum of $g$ copies of $\bbR \bbP^2$ has Euler characteristic $2-g$. Thus only the torus and Klein bottle are possible.
\end{pf}

\begin{pf}[Algebraic proof]
Elementary homotopy theory implies that if $M$ is a circle bundle over a circle, then there is an exact sequence
	\[
	1 \lra \pi_1(\bbS^1) \lra \pi_1(M) \lra \pi_1(\bbS^1) \lra 1\
	\]
of fundamental groups induced by the fibration. Thus $\pi_1(M)$ is an extension of $\bbZ$ by $\bbZ$, and some group theory implies that $\pi_1(M)$ is a semidirect product $\bbZ \ltimes_\phi \bbZ$, where
	\[
	\phi : \bbZ \lra \Aut(\bbZ) \cong \bbZ / 2
	\]
defines the semidirect product. Thus there are two choices: the trivial automorphism, giving $\bbZ \times \bbZ$, and a nontrivial semidirect product
	\[
	\langle a, b\ :\ a b a^{-1} = b^{-1} \rangle
	\]
where $a$ acts on $b$ by inversion. The trivial case gives the fundamental group of the torus, while the nontrivial case gives the fundamental group of the Klein bottle. Invariants like first homology show that no other closed surface has one of these groups as its fundamental group.
\end{pf}

The following results generalize the two proofs of \Cref{thm:2Dfibrations} in preparation for higher dimensions.

\begin{prop}\label{prop:Euler0}
Suppose $M$ is a compact manifold that fibers over $\bbS^1$. Then $\chi(M) = 0$.
\end{prop}

\begin{prop}\label{prop:FiberSubgroup}
Suppose $M$ is a compact manifold that fibers over $\bbS^1$ with connected fiber manifold $F$. Then $\pi_1(M)$ naturally admits a short exact sequence
	\[
	1 \lra \pi_1(F) \lra \pi_1(M) \lra \pi_1(\bbS^1) \lra 1
	\]
inducing a homomorphism of $\pi_1(M)$ onto $\bbZ$ with finitely generated kernel.
\end{prop}

The fact that the kernel is finitely generated in \Cref{prop:FiberSubgroup} is simply the fact that a compact manifold has finitely generated fundamental group. Motivated by this, an \emph{algebraic fibration} of a group $\Gam$ is a homomorphism onto $\bbZ$ with finitely generated kernel. These have been of significant interest in recent years (e.g., see \cite{Kielak}), and will make an appearance later in this article. If $M$ is aspherical, $\pi_1(F)$ is even of \emph{finite type}, meaning there is a finite $K(\pi_1(F),1)$ (i.e., finite apherical simplicial complex with fundamental group $\pi_1(F)$). The two restrictions from \Cref{prop:Euler0} and \Cref{prop:FiberSubgroup}, plus the paucity of fibered manifolds in dimension two, may leave the reader skeptical that fibrations are the right way to inductively study manifolds. Still we beat on.

\section{Three manifolds that fiber}\label{sec:3D}

Any compact $3$-manifold without boundary has Euler characteristic zero by Poincar\'e duality, so \Cref{prop:Euler0} no longer creates an obstruction to manifolds fibering. There is similarly no obstruction when all boundary components are tori. Circle bundles over a surface, along with a mild generalization allowing singular fibers called \emph{Seifert fiber spaces}, are well-understood and classified \cite[Ch.\ 10]{Mbook}. It ends up that the options for building compact $3$-manifolds fibered over the circle are much more numerous and varied. For one, the potential fibers have significantly larger automorphism groups than $\bbS^1$.

Consider the torus $T = \bbR^2 / \bbZ^2$ as the quotient of $\bbR^2$ by the square lattice $\bbZ^2$. Any matrix $\varphi \in \SL_2(\bbZ)$ acts on $\bbR^2$ permuting the cosets $[v] \coloneqq v + \bbZ^2$ of $\bbZ^2$ in $\bbR^2$, hence it induces an automorphism of $T$. Indeed,
	\[
	\varphi(v + \bbZ^2) = \varphi v + \varphi \bbZ^2 = \varphi v + \bbZ^2
	\]
since $\varphi$ preserves the integer lattice. In other words,
	\[
	\varphi \cdot [v] \coloneqq [\varphi v]
	\]
is a well-defined action of $\varphi$ on $T$. Note that $\varphi$ has a global fixed point at $[\,\vec{0}\,]$.

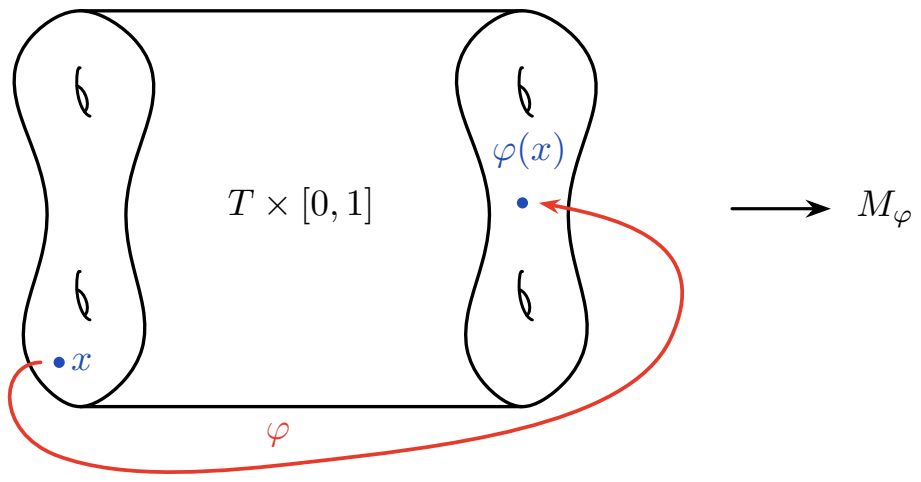
\begin{figure}[ht]
\centering
    \scalebox{.7}{\input{mapping_torus_diagram}}
\caption{A cartoon of a mapping torus}\label{fig:MapTori}
\end{figure}

Now, define the \emph{mapping torus}
	\[
	M_\varphi \coloneqq \frac{\displaystyle{T \times [0,1]}}{\displaystyle{\left((x, 0) \sim (\varphi(x), 1)\right)}}
	\]
of $\varphi$. See \Cref{fig:MapTori}.
Projection $T \times [0,1] \to [0,1]$ onto the second factor induces a projection of $M_\varphi$ onto $[0,1] / (0 \sim 1) = \bbS^1$ with fiber $T$. In other words, $M_\varphi$ fibers over the circle with fiber $T$. Of course, this construction works for any surface $T$ and any automorphism $\varphi$, and there is an induced exact sequence
	\[
	1 \lra \pi_1(T) \lra \pi_1(M_\varphi) \lra \bbZ \lra 1
	\]
of fundamental groups by \Cref{prop:FiberSubgroup}.

\begin{ex}\label{ex:Sol}
Consider the Fibonacci matrix\footnote{Technically, this is the square of the usual Fibonacci matrix.}
	\[
	\varphi \coloneqq \begin{pmatrix} 2 & 1 \\ 1 & 1 \end{pmatrix}
	\]
acting on the square torus $T$. This is an \emph{Anosov} diffeomorphism \cite[\S 1.7 \& 5.2]{BrinStuck}, and some basic linear algebra has the more profound consequence that $\varphi$ preserves a pair of \emph{transverse foliations} of $T$ by lines parallel to the eigendirections of $\varphi$. See \Cref{fig:GoldenFoliation}.
\begin{figure}[ht]
\centering
    \scalebox{.7}{\input{golden}}
\caption{The invariant foliations of the torus for the Fibonacci matrix $\varphi$, with expansion along the blue foliation and contraction along the red foliation.}\label{fig:GoldenFoliation}
\end{figure}
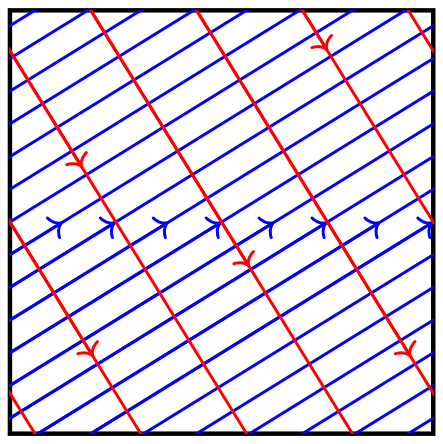

The associated mapping torus has fundamental group $\Gam \coloneqq \bbZ^2 \ltimes_\varphi \bbZ$, where $\bbZ$ acts on $\bbZ^2$ by $\varphi$. Then $M_\varphi$ can be described as the quotient of $\bbR^3$ by $\Gam$, where $((\al, \beta), n) \in \Gam$ with $n \in \bbN$ acts by
	\[
	\left((\al, \beta), n\right) \cdot (x,y,z) \coloneqq \big( f_{2 n + 1} x + f_{2 n} y + \al, f_{2 n} x + f_{2n - 1} y + \beta, z + n\big)
	\]
for $f_n$ the $n^{th}$ Fibonacci number under the convention that $f_0 \coloneqq 0$ and $f_1 \coloneqq 1$. That is, the action of $n$ on $(x,y)$ is by $\varphi^n$. Computing $((\al, \beta), n)$ for negative $n$ is left as an exercise for the reader.
\end{ex}

\begin{figure}[ht]
\centering
    \scalebox{.7}{\input{tetrahedron_face_gluings}}
\caption{The figure-eight knot complement as a once-punctured torus bundle, compared with the gluing of two ideal tetrahedra. Shaded triangles natural from the monodromy are placed on the front faces of the two tetrahedra. The four face gluings for the tetrahedra, front faces in black and back faces in grey, are given by vertex identifications.}\label{fig:8Glue}
\end{figure}
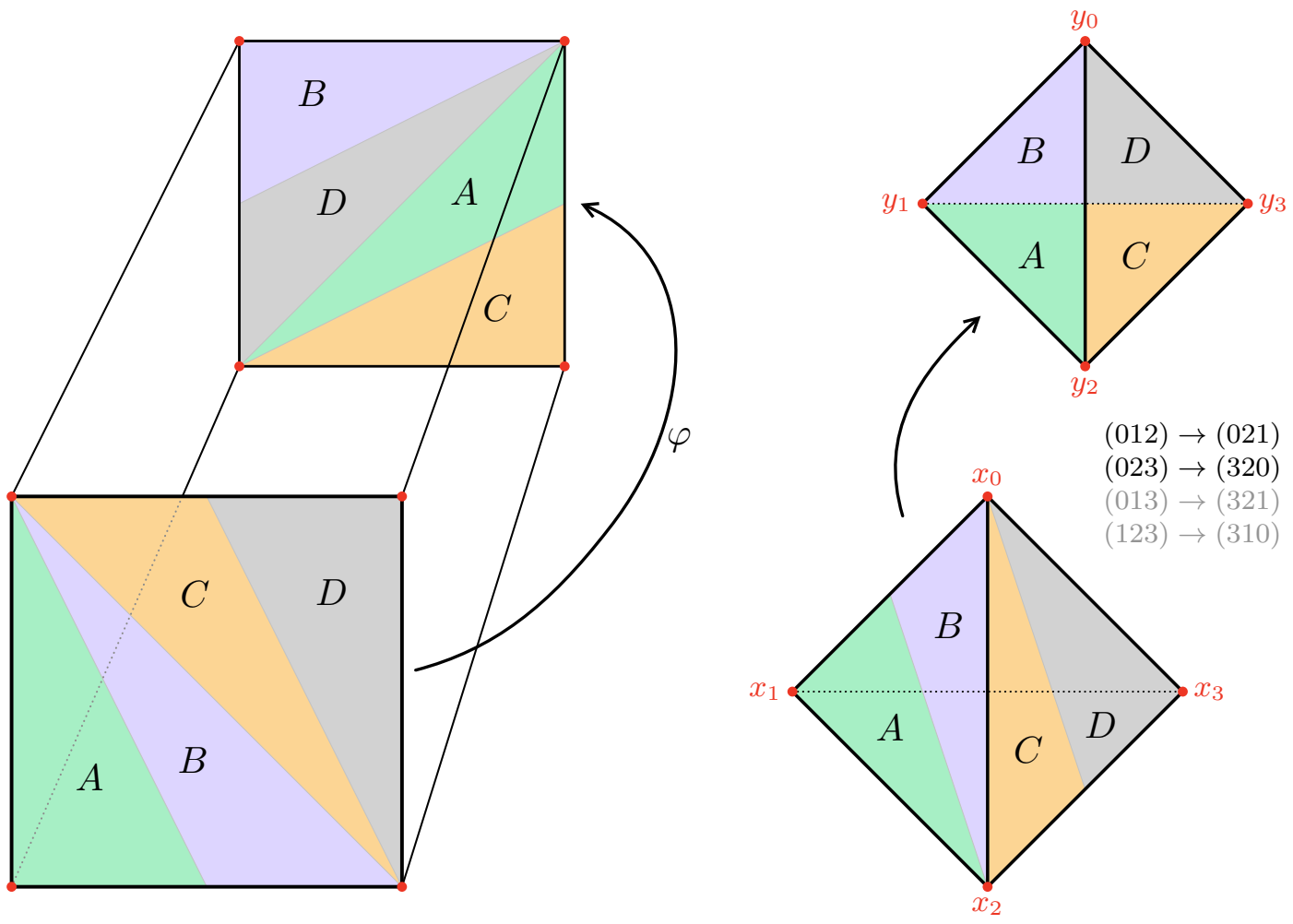

\begin{ex}\label{ex:8}
Consider the action of $\varphi$ from \Cref{ex:Sol} on
	\[
	T^\circ \coloneqq T \ssm \{[\, \vec{0}\, ]\}
	\]
with $T$ and $\varphi$ from \Cref{ex:Sol}. Since $[\, \vec{0}\, ]$ is a fixed point of $\varphi$, there is a well-defined $M_\varphi^\circ$ fibered over $\bbS^1$ with fiber $T^\circ$. Amazingly, $M_\varphi^\circ$ is homeomorphic to the figure-eight knot complement. It is a standard exercise for budding geometric topologists to struggle through visualizing this space as the union of two tetrahedra with their vertices removed, glued along faces in a way that gives the figure-eight knot complement. Moreover, these tetrahedra can be realized as \emph{ideal tetrahedra} in hyperbolic $3$-space (i.e., tetrahedra with geodesic faces and vertices on the ideal boundary $\wh{\bbC}$) in such a way that the figure-eight knot complement inherits a complete hyperbolic metric of finite volume. See \Cref{fig:8Glue}. More on this example and its profound importance later.
\end{ex}

\begin{rem}\label{rem:RealMultiplication}
There is another natural realization of $\varphi$ coming from number theory. Let
	\[
	\tau \coloneqq \frac{-1+\sqrt{5}}{2}
	\]
and $\calO \coloneqq \bbZ[\tau]$ be the ring of integers in $\bbQ(\sqrt{5})$. Then $\calO$ embeds discretely as a lattice in $\bbR^2$ by
	\[
	a + b \tau \mapsto (a + b \tau, a + b \conj{\tau})
	\]
with $\conj{\tau}$ the nontrivial Galois conjugate of $\tau$. This defines a $2$-torus $T_\tau$.

The square of the golden ratio
	\[
	\beta \coloneqq \frac{3 + \sqrt{5}}{2}
	\]
is then a unit of $\calO$ whose matrix with respect to the basis $\{1, \tau\}$ is precisely the matrix $\varphi$ from \Cref{ex:Sol} and \Cref{ex:8}. Extending this to $\bbR^2$ therefore defines an automorphism of $T_\tau$ equivalent under a change of basis to the one considered above.
\end{rem}

Before the reader gets too carried away with fibering all $3$-manifolds, there are many $3$-manifolds that cannot fiber over $\bbS^1$ for basic reasons. For example, there are many constructions of \emph{rational homology spheres}, which have $H^1(M)$ trivial. A fibration induces an infinite order class in $H^1(M)$ by pull-back from $\bbS^1$, so $M$ cannot fiber.

\begin{ex}\label{ex:Dehn}
Let $K$ be a knot in $\bbS^3$, $N(K)$ an open regular neighborhood of $K$, and $M \coloneqq \bbS^3 \ssm N(K)$. The operation of \emph{Dehn filling} with slope $(p,q) \in \bbZ^2$, $\gcd(p,q) = 1$, creates a closed $3$-manifold $M(p,q)$ by gluing a solid torus $S$ to the boundary $\partial M$. Specifically, glue $\partial S$ to $\partial M$ so that meridians of $\partial S$ bounding a disk in the solid torus are identified with $(p,q)$ curves on $\partial M$ for standard meridian-longitude coordinates for the knot. See \cite[\S 11.3]{Mbook}. This is a rich source of rational homology spheres.
\end{ex}

The following observation about Dehn filling and the fundamental group will be important for the applications of \Cref{thm:FiberThm} to geometric group theory.

\begin{rem}\label{rem:DehnKernel}
Notice that Dehn filling can be done on a torus boundary component $T$ of a compact $3$-manifold $M$, once a `meridian/longitude pair' $m, \ell$ is chosen for $\pi_1(T)$. Suppose that $T$ is $\pi_1$-injective, and hence determines a $\bbZ^2$ subgroup of $\pi_1(M)$. Dehn filling then kills $m^p \ell^q$, hence the image of $\bbZ^2$ in $\pi_1(M(p,q))$ is cyclic.
\end{rem}

Even having nontrivial $H^1(M)$ is also not enough to guarantee a fibration, and there are classical obstructions. For example, let $M \coloneqq \bbS^3 \ssm K$ be a knot complement. If the Alexander polynomial $\Del_K(t)$ is not monic, then $M$ cannot fiber over $\bbS^1$ \cite[\S 10.H]{Rolfsen}. In short, this condition is an obstruction to $\pi_1(M) \to \bbZ$ having finitely generated kernel, hence $M$ cannot fiber by \Cref{prop:FiberSubgroup}. Amazingly, the fundamental group does detect fibrations. Indeed, Stallings \cite[Thm.\ 1 \& 2]{Stallings} proved that \Cref{prop:FiberSubgroup} is essentially an if and only if:

\begin{thm}[Stallings fibration theorem]\label{thm:Stallings}
Let $M$ be a compact, connected, orientable, $3$-manifold (possibly with boundary) where every properly embedded $2$-sphere bounds a ball, and $\rho : \pi_1(M) \to \bbZ$ be a surjective homomorphism with finitely generated kernel. Then $\rho$ is induced by a fibration of $M$ over $\bbS^1$ with surface fiber $T$ (possibly with boundary).
\end{thm}

What then are the fibered $3$-manifolds? Fast-forwarding through 50 years of low-dimensional topology will focus this investigation intensely on hyperbolic $3$-manifolds. A $3$-manifold $M$ is called \emph{prime} if any connected sum decomposition ${M = M_1 \# M_2}$ has either $M_1$ or $M_2$ homeomorphic to $\bbS^3$, hence the other is homeomorphic to $M$. The following result is the culmination of a long story starting with Kneser in the 1920s, then Milnor in the 1960s \cite{Milnor}, and ending with Perelman in the 2000s \cite{Perelman1, Perelman2, Perelman3, Morgan}.

\begin{thm}[Prime decomposition and Geometrization]\label{thm:JSJ}
Let $M$ be an orientable, compact $3$-manifold.
\begin{itemize}

\item[$\star$] Then $M$ can be written uniquely, up to permutations and trivial connected sum with $\bbS^3$, as a connected sum $M = M_1 \# \cdots \# M_r$ of prime factors.

\item[$\star$] If $\partial M$ is empty or consists only of tori, each $M_j$ can then be cut along $\pi_1$-injective tori and Klein bottles in a canonical way so that the interior of each piece of the decomposition admits a complete Riemannian metric modeled on one of eight homogeneous, simply connected Riemannian manifolds:
\begin{align*}
\bbS^3 && \bbE^3 && \bbH^3 \\
\mathrm{Nil} && \mathrm{Sol} && \widetilde{\PSL}_2(\bbR) \\
\bbS^2 \times \bbR && \bbH^2 \times \bbR
\end{align*}

\end{itemize}
\end{thm}

For these so-called \emph{eight Thurston geometries}, there are deep ties to fibrations; see \cite{Scott} and \cite[Ch.\ 12]{Mbook}. In many cases, the manifold is Seifert fibered, which implies it has a finite cover that is a circle bundle over a surface. For example, manifolds with $\wt{\PSL}_2(\bbR)$ geometry are finitely covered by circle bundles over hyperbolic surfaces with negative Euler number. Other cases have finite covers that naturally fiber over $\bbS^1$, e.g., from the product structure on the model space. In all, seven of the eight geometries have been known for quite some time to give manifolds that \emph{virtually fiber} over either a surface or $\bbS^1$ (sometimes both), where a manifold virtually has a property when it has some finite covering that has that property. See \Cref{tb:8Geoms}.
\begin{table}[ht]
\begin{tabular}{|c|c|c|}
\hline
Universal cover & Seifert fibered? & Virtually fibered over $\bbS^1$? \\
\hline
$\bbS^3$ & $\checkmark$ & $\times$ \\
$\bbE^3$ & $\checkmark$ & $\checkmark$ \\
$\mathrm{Nil}$ & $\checkmark$ & $\checkmark$ \\
$\mathrm{Sol}$ & $\times$ & $\checkmark$ \\
$\protect\widetilde{\PSL}_2(\bbR)$ & $\checkmark$ & $\times$ \\
$\bbS^2 \times \bbR$ & $\checkmark$ & $\checkmark$ \\
$\bbH^2 \times \bbR$ & $\checkmark$ & $\checkmark$ \\
\hline
\end{tabular}
\caption{Seifert fibrations and virtual fibrations for closed manifolds in seven of the eight Thurston geometries have been well-understood for quite a long time.}\label{tb:8Geoms}
\end{table}

\begin{ex}\label{ex:Sol2}
\Cref{ex:Sol} gives an example of a manifold with $\mathrm{Sol}$ geometry. Replacing the matrix $\varphi$ with
	\[
	\psi \coloneqq \begin{pmatrix} 1 & 1 \\ 0 & 1 \end{pmatrix}
	\]
gives a mapping torus with $\mathrm{Nil}$ geometry.
\end{ex}

It ends up that the hyperbolic $3$-manifold case is by far the most difficult to understand from this perspective. Work of many people, notably Thurston \cite{ThurstonBull}, Wise \cite{Wise}, and Agol \cite{AgolCriterion, AgolVF}, led to the resolution of Thurston's famous virtual fiber question \cite[Q.\ 6.18]{ThurstonBull}. See \cite{Bestvina} for an account of the following important theorem.

\begin{thm}[Virtual fibering]\label{thm:VF3}
Let $M$ be a compact $3$-manifold, possibly with boundary, so that the interior of $M$ admits a complete hyperbolic metric of finite volume. Then $M$ has a finite cover that fibers over $\bbS^1$.
\end{thm}

Thus all orientable compact $3$-manifolds with empty or toroidal boundary can be built from applying canonical cut-and-paste operations to manifolds that are finitely covered by either a circle bundle over a surface or a surface bundle over a circle. However, this falls quite a bit short of being a classification in the sense of the classification of $2$-manifolds, where there is a concrete enumeration. For example, there is little known about controlling the degree of a fibered cover and organizing redundancy from different mapping tori being homeomorphic.

\begin{rem}\label{rem:Cusps}
Suppose $M$ is homeomorphic to the interior of a compact, orientable $3$-manifold $\conj{M}$ with nonempty boundary, and $\conj{M}$ fibers over $\bbS^1$. This induces a fibration of the boundary, hence all connected components of the boundary are tori by \Cref{thm:2Dfibrations}. Thus $M$ can be considered as the interior of a compact manifold with Euclidean boundary.

When the interior of $M$ admits a complete hyperbolic metric of finite volume, this is connected to the \emph{thick-thin decomposition} \cite[Ch.\ 4]{Mbook}. If $M$ is a connected, orientable finite volume hyperbolic $n$-manifold that is not compact, then it has a finite collection of topological ends, each homeomorphic to a compact Euclidean $(n-1)$-manifold times $[0, \infty)$. See \Cref{fig:Cusps}. These ends are called the \emph{cusps}, and the Euclidean manifolds are called the \emph{cusp cross-sections}.
\end{rem}
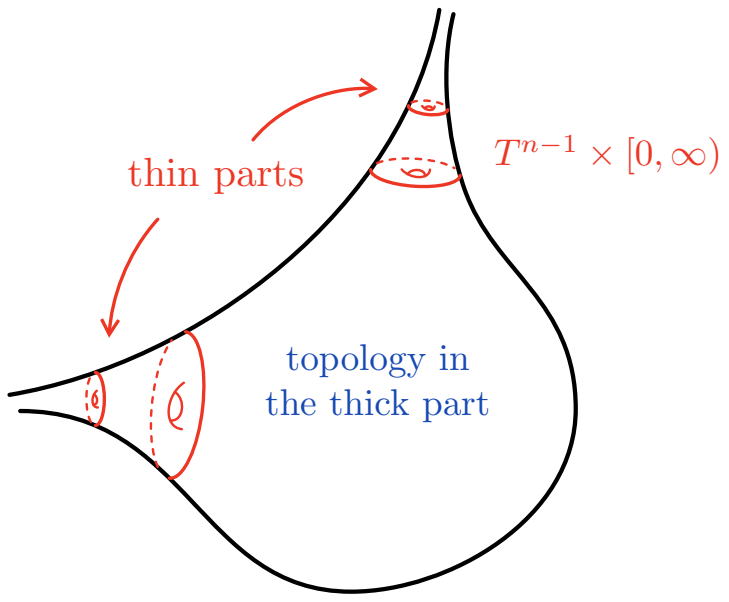
\begin{figure}[ht]
\centering
    \scalebox{.7}{\input{thick_thin_parts}}
\caption{The thick part, containing most of the topology, and the thin part, consisting of the cusps with cross-section a Euclidean manifold $T^{n-1}$.}\label{fig:Cusps}
\end{figure}

Still, \Cref{thm:VF3} didn't appear out of the ether. As part of his groundbreaking work in the late 1970s and early 1980s, Thurston gave a robust recipe for constructing hyperbolic $3$-manifolds that fiber over the circle \cite[Thm.\ 0.1]{Thurston}. This was very much inspired\footnote{The author of this article is hopeful the work of Martelli and collaborators will have a similar impact on higher-dimensional hyperbolic geometry as the hyperbolic structure on the figure-eight knot complement had on $3$-manifold theory.} by work of Riley \cite{Riley} and J{\o}rgensen \cite{Jorgensen} on the complete hyperbolic structure on the figure-eight knot complement and its realization as a once-punctured torus bundle with monodromy induced by the Anosov diffeomorphism of the torus described in \Cref{ex:8}. Thurston's general recipe is as follows.

\begin{thm}[Hyperbolic mapping tori]\label{thm:ThFiber}
Let $T$ be a compact surface, possibly with boundary, and negative Euler characteristic. A homeomorhpism $\varphi : T \to T$ is isotopic to a pseudo-Anosov homeomorphism if and only if the interior $M_\varphi^\circ$ of the mapping torus $M_\varphi$ admits a complete hyperbolic structure of finite volume.
\end{thm}

There are many equivalent definitions of a pseudo-Anosov homeomorphism $\varphi$ of a surface $T$. Perhaps the simplest is that, away from some low complexity examples, if no nontrivial power of $\varphi$ fixes the isotopy class of an essential, nonperipheral simple closed curve on $T$, then $\varphi$ is isotopic to a pseudo-Anosov homeomorphism \cite[Ch.\ 13]{FarbMargalit}. The following equivalent definition (e.g., see \cite[\S III.3.4]{Abikoff} or \cite[Ch.\ 13 \&14]{FarbMargalit}) will be key for Martelli's notion of a higher-dimensional pseudo-Anosov homeomorphism.

\begin{thm}[Characterizing surface pseudo-Anosovs]\label{thm:pAequiv}
A self-homeomorphism ${\varphi : T \to T}$ of a compact surface $T$ with negative Euler characteristic and interior $T^\circ$ is pseudo-Anosov if and only if the space $\conj{T}$ obtained by collapsing boundary components to cusp points has  a singular Euclidean metric with singularities at a finite set $\calP \coloneqq \{p_1, \dots, p_r\}$ of points on $\conj{T}$ so that:
\begin{itemize}

\item[$\star$] The singularities at each $p_j \in T^\circ \cap \calP$ have cone angle $k \pi$ for some $k \in \bbN$ with $k \geq 3$.

\item[$\star$] There are singularities of cone angle $k \pi$ for some $k \in \bbN\ssm\{2\}$ at the cusp points in $\calP$.

\item[$\star$] There are two orthogonal foliations $\calF^s, \calF^u$ of $T \ssm \calP$ by Euclidean geodesics.

\item[$\star$] The map $\varphi$ preserves each foliation, stretching $\calF^u$ by some $\lam > 1$ and contracting $\calF^s$ by $1 / \lam$.

\end{itemize}
\end{thm}

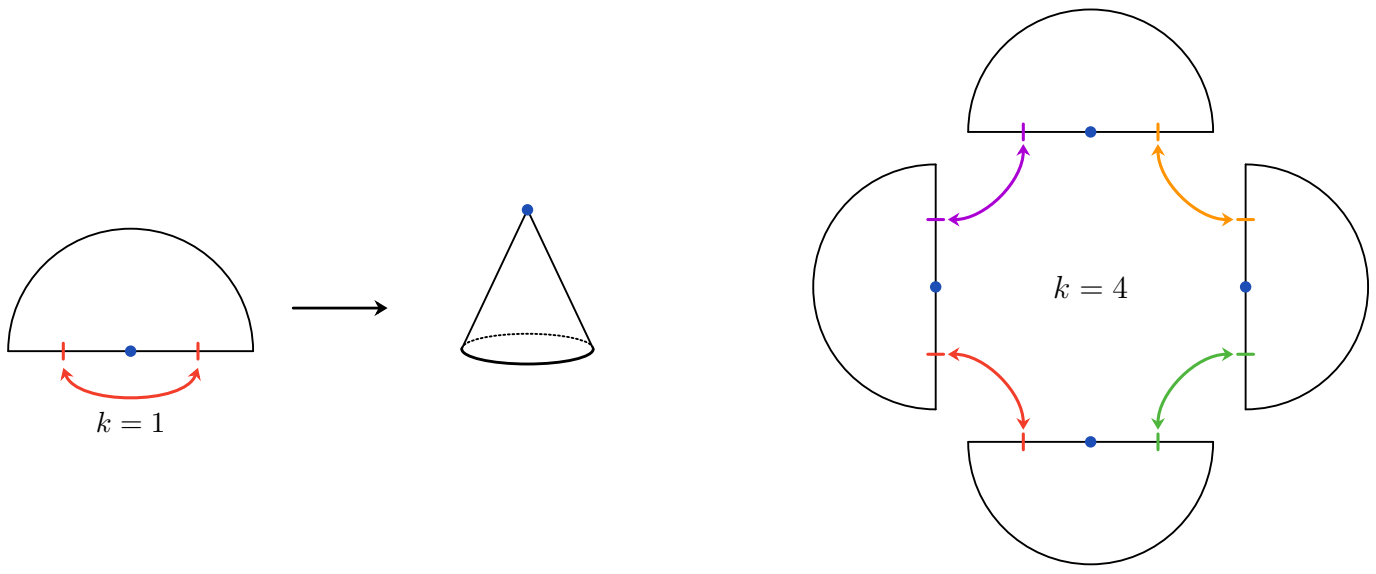
\begin{figure}[ht]
    \scalebox{.5}{\input{semicircle_gluing_diagram_final}}
\caption{Euclidean cone points for $k = 1$ and $k = 4$.}\label{fig:ConePts}
\end{figure}

\begin{figure}[ht]
\centering
    \scalebox{.9}{\input{surface_literal_v13}}
\caption{A singularity of a foliation on a surface}\label{fig:SurfaceFoliation}
\end{figure}
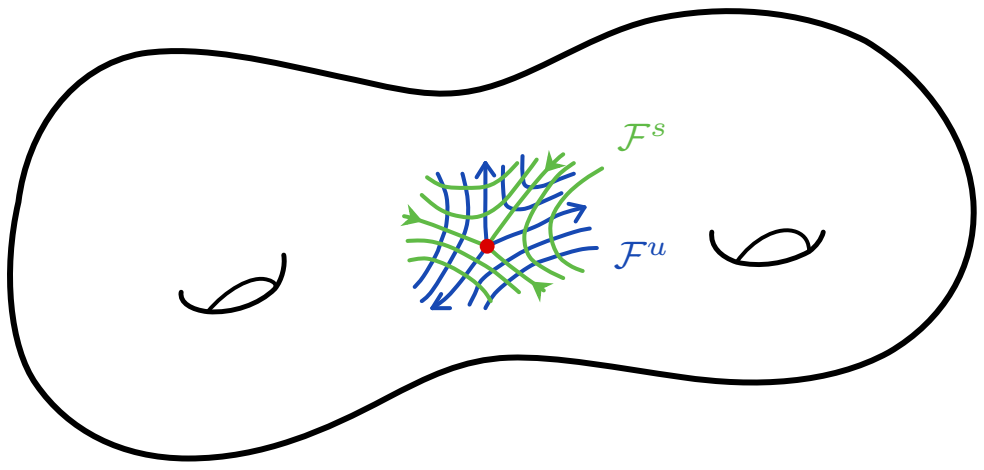

A foliation here means a partition away from the singular points into disjoint $1$-dimensional submanifolds that locally look like parallel lines in the plane. Generically, the pair of foliations for $\varphi$ thus look locally like the expanding and contracting lines for a real matrix with distinct eigenvalues. Having cone angle $k \pi$ at a singular point means that the Euclidean structure is degenerate in the sense that it locally looks like $k$ copies of the half disk at the origin glued together cyclically as in \Cref{fig:ConePts}. See \Cref{fig:SurfaceFoliation} for the local behavior of the orthogonal foliations near a singular point.

One key difference between the other seven geometries and $\bbH^3$ is that the fibration is highly unnatural from a hyperbolic geometry viewpoint. In the other cases, one `expects' the fibration to exist based on the structure of the universal cover, and the virtual part of finding a fibration only comes from `obvious' symmetries. In contrast, the map on universal covers $\bbH^2 \to \bbH^3$ induced by the inclusion of the fiber into a fibered hyperbolic $3$-manifold is badly distorted \cite[\S 5]{ThurstonBull}. A key insight, due to Agol \cite{AgolCriterion}, is that connections with groups like right-angled reflection groups can lead to virtual fibrations.

\begin{ex}
Let $M = \Gam \bs \bbH^3$ for $\Gam$ a torsion-free finite index subgroup of a \emph{Bianchi group} $\PSL_2(\calO_d)$, where $\calO_d$ is the ring of integral elements of the field $\bbQ(\sqrt{-d})$ for $d \in \bbN$ square-free. Agol, Long, and Reid \cite{ALR} proved that $\Gam$ has a finite index subgroup that can be nicely embedded as a subgroup of a group of isometries of hyperbolic $6$-space generated by reflections in the sides of a polyhedron with all dihedral angles $\pi/2$. By Agol's later work \cite{AgolCriterion}, this proves that $M$ virtually fibers over the circle.
\end{ex}

More precisely, and critically for the higher-dimensional examples, is that the reflection group acting on hyperbolic $6$-space studied by Agol, Long, and Reid leading to virtual fibration of the Bianchi groups via \cite{AgolCriterion} is in fact a \emph{right-angled Coxeter group}. Now, it is time to stretch out our arms farther to higher dimensions.

\section{Reflections on Coxeter groups}\label{sec:Coxeter}

Abstractly, a right-angled Coxeter group is defined by a graph $X$, where vertices represent generators of order two and edges represent generators that commute. In particular, there is a generator $\gam_v$ with $\gam_v^2 = 1$ for each $v$ in the vertex set $V(X)$, and a relation $[\gam_v, \gam_w] = 1$ if and only if $v,w$ are connected by an edge in $E(X)$.

\begin{ex}
The complete graph on $n$ vertices gives the elementary $2$-group $(\bbZ / 2)^n$.
\end{ex}

\begin{ex}
The group generated by reflections in the sides of a Euclidean square has presentation
	\[
	\left\langle a, b, c, d\ :\ a^2, b^2, c^2, d^2, [a,b], [b,c], [c,d], [d,a] \right\rangle
	\]
and thus is the right-angled Coxeter group on the $1$-skeleton of the square. Similarly, there is a right-angled $n$-gon in $\bbH^2$ for all $n \ge 5$, and the group generated by reflections in the sides of the $n$-gon is the right-angled Coxeter group on the $1$-skeleton of that polygon.
\end{ex}

The $5$-dimensional case of the following important family of examples will be immensely important for the remainder of this survey.

\begin{ex}\label{ex:SOZ}
As before, consider the standard hyperboloid model
	\[
	\bbH^n \coloneqq \{(x_0, \dots, x_n) \in \bbR^{n+1}\ :\ x_0 > 0 \textrm{ and } -x_0^2 + x_1^2 + \cdots + x_n^2 = -1\}
	\]
of hyperbolic $n$-space. The group $\Gam^n \coloneqq \Orth^+(n, 1; \bbZ)$ of integer matrices preserving $\bbH^n$ acts discretely with finite-volume quotient, and the subgroup
\[
\Gam_2^n \coloneqq \{\gam \in \Orth^+(n, 1; \bbZ)\ :\ \gam \equiv \Id \pmod{2}\}
\]
of matrices congruent to the identity modulo $2$ is a right-angled Coxeter group for all $2 \le n \le 7$. More precisely, there is a realization $\Del^n$ of the $n$-simplex as a polyhedron in $\bbH^n$ so that $\Gam_2^n$ is generated by reflections through the faces of the smallest right-angled Coxeter polytope $P^n$ that can be assembled using copies of $\Del^n$ \cite[\S 2]{ERT}. In low dimensions, $P^2$ is a triangle with one right-angled vertex and two ideal vertices (see \Cref{fig:O21Z}), $P^3$ is the union of two tetrahedra and has two vertices in $\bbH^3$ and three ideal vertices, and $P^4$ is (in a conformal ball model for $\bbH^4$) the intersection of a right-angled realization of the $24$-cell with the positive hexadecant of $\bbR^4$; see \cite{RT1} for more on all three. See \cite{RT2} for a description of $P^5$.
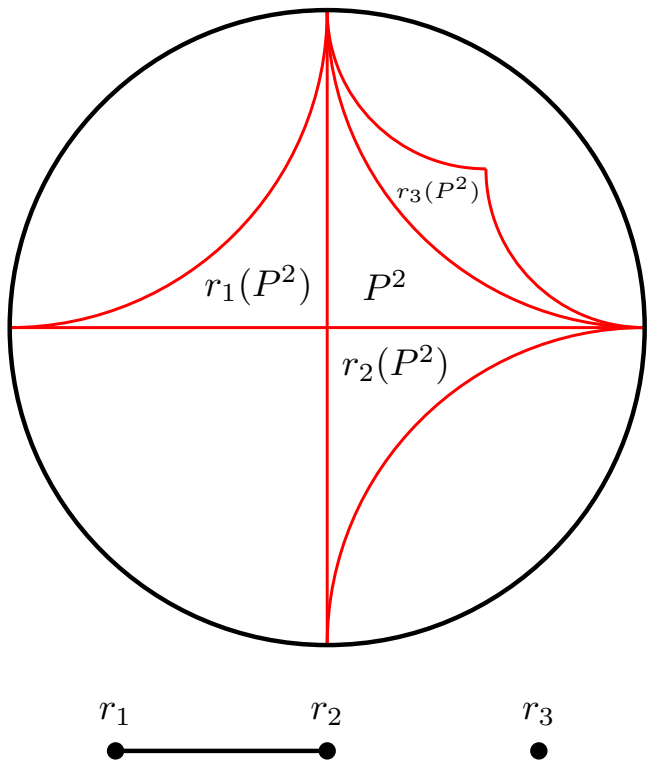
\begin{figure}[ht]
\centering
    \scalebox{.7}{\input{reflect}}
\caption{The right-angled polyhedron for $\Gam_2^2$ and the graph for its Coxeter group.}\label{fig:O21Z}
\end{figure}
\end{ex}

Right-angled Coxeter groups provide key examples of discrete groups of isometries of hyperbolic space in what one might call `low higher dimensions'. Given the hands-on nature of their presentations and the well-developed general theory of Coxeter groups \cite{Davis}, they end up being a very fertile proving ground for determining whether or not well-known phenomena in dimensions $2$ and $3$ have higher-dimensional analogues. This is particularly true for fibrations, at least in the algebraic sense defined in \Cref{sec:Surfaces}; for instance, see \cite{IMM2} and references therein.

Before returning to fibrations, algebraic and geometric, a small point should be emphasized. The ultimate goal is to build hyperbolic manifolds, which are quotients of $\bbH^n$ by groups acting properly discontinuously and freely. Right-angled Coxeter groups have torsion, and hence a realization as a discrete group of isometries of $\bbH^n$ only gives the properly discontinuous part of that puzzle. However, there is a beautiful way to construct torsion-free subgroups, which then act freely, by \emph{colorings}.

Suppose $\Gam$ is a right-angled Coxeter group with $n$ generators and defining graph $X$. Then a coloring $\calC$ of the vertices of $X$ by $k \le n$ colors defines a homomorphism $\rho_{\calC}$ from $\Gam$ to $(\bbZ / 2)^k$, simply by numbering the standard generators for $(\bbZ / 2)^k$ and sending the generator of $\Gam$ for a vertex $v$ to the generator of $(\bbZ / 2)^k$ associated with the color $\calC(v)$ of $v$. Furthermore, determining whether or not the kernel of $\rho_{\calC}$ is torsion-free is a simple combinatorial matter: adjacent vertices should always have different colors.

A \emph{state} $\calS$ then partitions the vertices $V(X)$ into two disjoint subsets $R$ and $B$ with $R \cup B = V(X)$. Call a state $\calS$ \emph{legal} if the subgraphs induced by $R$ and $B$ are both nonempty and connected. A \emph{move} at $v \in V(X)$ is $m_v \in (\bbZ / 2)^{V(X)}$ so that $v \in m_v$ and $y \notin m_v$ if $(v, y) \in E(X)$ is an edge. A move is an action on states $\calS \mapsto m_v(\calS)$ that changes the color at $v$, does not change the color of any of its neighbors, and is unrestricted otherwise. Note then that a move at $v$ can be a move at $w$ if they are not connected by an edge. Let $M$ be the subgroup of $(\bbZ / 2)^{V(X)}$ generated by the $m_v$ for all $v \in V(X)$. Then $\calS$ has a \emph{legal orbit} if there is a system of moves so that $m(\calS)$ is legal for all $m \in M$.

A coloring $\calC$ determines a system of moves with $M$ the image in $(\bbZ / 2)^{V(X)}$ of the homomorphism induced by $\calC$. In particular, given a coloring, one can search for a state with a legal orbit. Using Bestvina--Brady combinatorial Morse theory \cite{BestvinaBrady}, an essential tool for studying cohomological finiteness properties of groups through geometric group theory, Jankiewicz, Norin, and Wise proved the following theorem that has come to be of profound use in recent years \cite[\S 4.b]{JNW}.

\begin{thm}[Algebraic fibrations of right-angled Coxeter groups]\label{thm:JNW}
Let $\Gam$ be the right-angled Coxeter group on a graph $X$. Suppose $X$ admits a state $\calS$ and a system of moves with a legal orbit. Then $\Gam$ has a finite index subgroup that admits an algebraic fibration, i.e., a homomorphism onto $\bbZ$ with finitely generated kernel.
\end{thm}

Note that, by \Cref{thm:Stallings}, this theorem easily constructs virtual fibrations of hyperbolic $3$-manifolds over $\bbS^1$ via right-angled reflection groups acting on $\bbH^3$. For general right-angled Coxeter groups these kernels are most often not finitely presented \cite[Main Thm.]{BestvinaBrady}, and hence cannot be the fundamental group of a compact fiber of a fibration. In particular, it seems very unlikely that these methods will produce true fibrations over the circle in higher dimensions. Fortunately, there is a remarkable exception to the rule.

\section{Higher dimensions, like five}\label{sec:Fiber5}

First, a comment on \emph{Why not dimension four?} Even-dimensional hyperbolic manifolds of finite volume have nonvanishing Euler characteristic by Chern's Gauss--Bonnet theorem, hence they cannot fiber over $\bbS^1$ by \Cref{prop:Euler0}. There are, however, two interesting directions one could take.
\begin{itemize}

\item[$\star$] Perfect circle-valued Morse functions. These are maps $M \to \bbS^1$ whose singular behavior is optimal in the sense that it has exactly $\chi(M)$ critical points, all of Morse index two. See \cite{BM} for examples of hyperbolic $4$-manifolds with perfect circle-valued Morse functions.

\item[$\star$] Surface bundles over a surface. Now, the Euler characteristic is no longer an obstruction if each surface has genus at least two. It is now known that there are atoroidal surface bundles over a surface \cite{KentLeininger}, but whether or not there could be a hyperbolic example remains a major open problem.

\end{itemize}
The proof of \Cref{thm:FiberThm} by Italiano, Martelli, and Migliorini follows the path set up by \Cref{sec:Coxeter}.

\begin{pf}[Sketch of the first proof of \Cref{thm:FiberThm}]
The proof considers subgroups of the right-angled Coxeter group from \Cref{ex:SOZ} generated by reflections in the polyhedron $P^5$. This polyhedron has $10$ ideal vertices and $16$ inside $\bbH^5$. The authors previously found a coloring by $8$ colors that gives an algebraic fibration of a $(\bbZ / 2)^8$ cover $M$ of $\Gam_2^5 \bs \bbH^5$ via \Cref{thm:JNW}. Unfortunately, this system of moves cannot produce a fibration, since it is trivial on some cusps. Some modifications produce a map to the circle that is nontrivial on all cusps. Then $M$ is the interior of a compact manifold $\conj{M}$ with $40$ boundary components each homeomorphic to the $4$-torus.

The Bestvina--Brady Morse theory used to prove \Cref{thm:JNW} is then analyzed in great detail. The induced map $M \to \bbS^1$ is built with regard to a decomposition of $M$ as an affine cell complex. The vertices of the links of vertices then are partitioned into the \emph{ascending} and \emph{descending} vertices, determining ascending and descending subcomplexes $\mathrm{Link}_\uparrow(v)$ and $\mathrm{Link}_\downarrow(v)$ of the link. Specifically, on each cell the map lifts to an affine function to $\bbR$, and the minima (resp.\ maxima) give the ascending (resp.\ descending) subcomplexes. See \Cref{fig:Morse}.
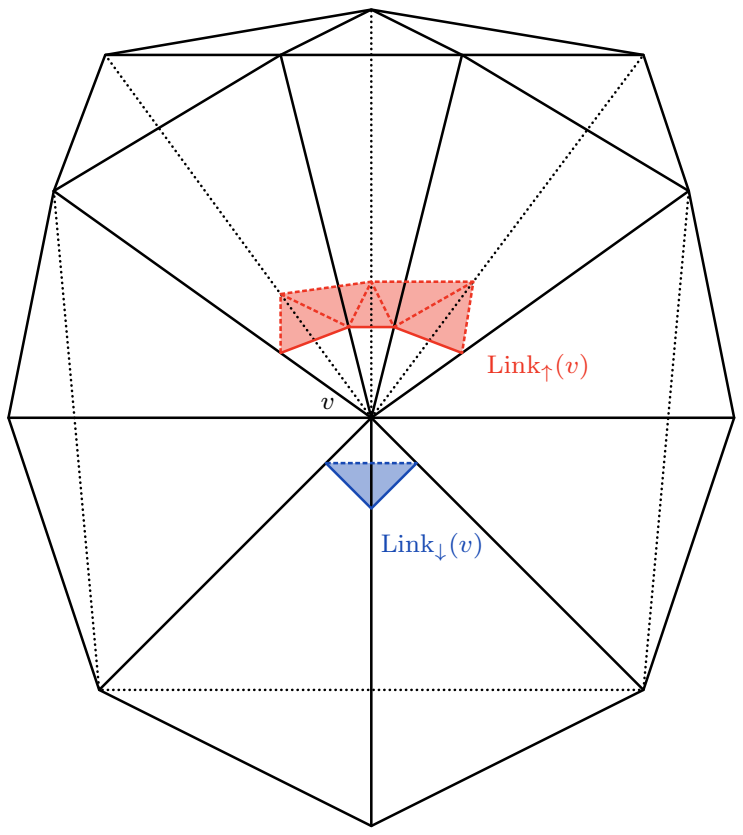
\begin{figure}[ht]
\centering
    \scalebox{.6}{\input{ascending_descending_links}}
\caption{The ascending and descending links $\mathrm{Link}_\uparrow(v)$ and $\mathrm{Link}_\downarrow(v)$ for the height function.}\label{fig:Morse}
\end{figure}

Italiano, Martelli, and Migliorini then prove the following general theorem, which echoes the previously-mentioned work of Battista and Martelli \cite{BM} on perfect circle-valued Morse functions.

\begin{thm}[Smoothing combinatorial Morse fibrations]\label{thm:IMMcombinatorial}
Suppose $W$ is a compact, smooth manifold of dimension at most $5$ and $f : W \to \bbS^1$ is a Morse function with respect to an affine cellular decomposition of $W$ that gives a compatible PL structure. If the ascending and descending links can be collapsed to points, then $f$ is homotopic to a smooth fibration.
\end{thm}

The idea is fairly simple: preimages of intervals with endpoints not the standard cellular base point for $\bbS^1$ are piecewise linearly equivalent to a product. Thus one can homotope $f$ into a PL fibration, where in dimension five and below one can smooth this into a fibration \cite{HirschMazur, Munkres}. Recall from \Cref{sec:Coxeter} that one also must choose a state to accompany the coloring. After finding the right state and moves on the vertices of the Coxeter graph for $P^5$ (i.e., the dual graph to the faces of the polyhedron), some combinatorial calculations show that the links are indeed collapsible. This suffices to prove the theorem.
\end{pf}

The remainder of this section is dedicated to higher-dimensional pseudo-Anosov mappings and Martelli's alternate proof of \Cref{thm:FiberThm}. Recall from \Cref{rem:RealMultiplication} that the realization of the figure-eight knot complement as a once-punctured torus bundle over the circle has ties to number theory, where the torus is defined by the ring of integers in $\bbQ(\sqrt{5})$ and the automorphism is induced through multiplication by the square of the golden ratio. The starting point here is of a very similar nature.

\medskip

\noindent
\emph{Step 1: A $4$-torus}
\noindent

\medskip

Let $\zeta \coloneqq e^{2 \pi i / 5}$ be a primitive $5^{th}$ root of unity. Then $\zeta$ is a root of the irreducible polynomial $t^4 + t^3 + t^2 + t + 1$ in $\bbZ[t]$, which means that any four of $\{1, \zeta, \cdots, \zeta^4\}$ are linearly independent over $\bbQ$ and the fifth is a linear combination of the others. Furthermore,
	\begin{align*}
	v_0 &\coloneqq (1,1) & v_1 &\coloneqq (\zeta, \zeta^2) \\
	v_2 &\coloneqq (\zeta^2, \zeta^4) & v_3 &\coloneqq (\zeta^3, \zeta)
	\end{align*}
are vectors in $\bbC^2$ that are linearly independent over $\bbR$, so they generate a lattice $\Lam \cong \bbZ^4$. Let $T \coloneqq \Lam \bs \bbC^2$ be the associated $4$-torus.

Note that $\Lam$ is a subring of $\bbC^2$ isomorphic to the cyclotomic ring $\bbZ[\zeta]$. Specifically, this is given by taking a different choice of Galois embedding of $\bbZ[\zeta]$ into $\bbC$ for each coordinate, then taking the product embedding. As a subring, $\Lam$ is invariant under multiplication by elements of $\bbZ[\zeta]$. For example,
	\[
	\wt{r}(z, w) \coloneqq (\zeta z, \zeta^2 w)
	\]
fixes $\Lam$, and thus descends to a holomorphic $r : T \to T$ that is an isometry for the flat metric induced by the Euclidean metric on $\bbC^2$. The reader can also check that the antiholomorphic mapping
	\[
	\wt{s}(z, w) \coloneqq (-\conj{z}, -\conj{w})
	\]
preserves $\Lam$ and descends to an antiholomorphic $s \in \Isom(T)$. Moreover,
	\[
	s \circ r \circ s = r^{-1}
	\]
and hence $\langle r, s \rangle$ is a subgroup of $\Isom(T)$ isomorphic to the dihedral group $D_{10}$ on the pentagon.

\medskip

\noindent
\emph{Step 2: A singular flat metric on the $4$-sphere}
\noindent

\medskip

Martelli then shows the following about the quotient $\calO \coloneqq T / D_{10}$.
\begin{itemize}

\item[$\star$] The flat structure on $T$ descends to a flat orbifold structure on $\calO$ with:
\begin{itemize}
\item[$\diamond$] Five singular points, $p_1, \dots, p_5$, where a neighborhood of $p_j$ looks like the cone on $D_{10} \bs \bbS^3$.
\item[$\diamond$] There is a (Lagrangian) torus $\wh{Y}$ in $T$ fixed by $s$ that descends to a torus $Y$ on $\calO$, and the link in $\calO$ of a point on $Y \ssm \{p_j\}$ is $(\bbZ / 2) \bs \bbS^3$, where $\bbZ / 2$ acts on $\bbS^3$ by rotation by $\pi$ around a great circle.
\end{itemize} 

\item[$\star$] Both $D_{10} \bs \bbS^3$ and $(\bbZ / 2) \bs \bbS^3$ are homeomorphic to $\bbS^3$, and $\calO$ is homeomorphic to $\bbS^4$.

\end{itemize}
Specifically, the flat structure on $T$ descends to a singular metric on $\calO$ that is locally the cone over a compact, connected spherical cone $3$-manifold; see \cite[\S 1.7]{MpA}. The singular set is the locus of points where the link is not isometric to $\bbS^3$.

\medskip

\noindent
\emph{Step 3: The branched cover of $\bbS^4$}
\noindent

\medskip

\begin{figure}[ht]
\centering
    \scalebox{.6}{\input{torus_quotient_diagram}}
\caption{The branched cover $W_3$ of $\bbS^4$ over the image $Y$ of the Lagrangian torus $\wh{Y}$ fixed by $s$. The five marked points on $Y$, which make up the zero-dimensional stratum, have link the figure-eight knot.}\label{fig:Branched}
\end{figure}
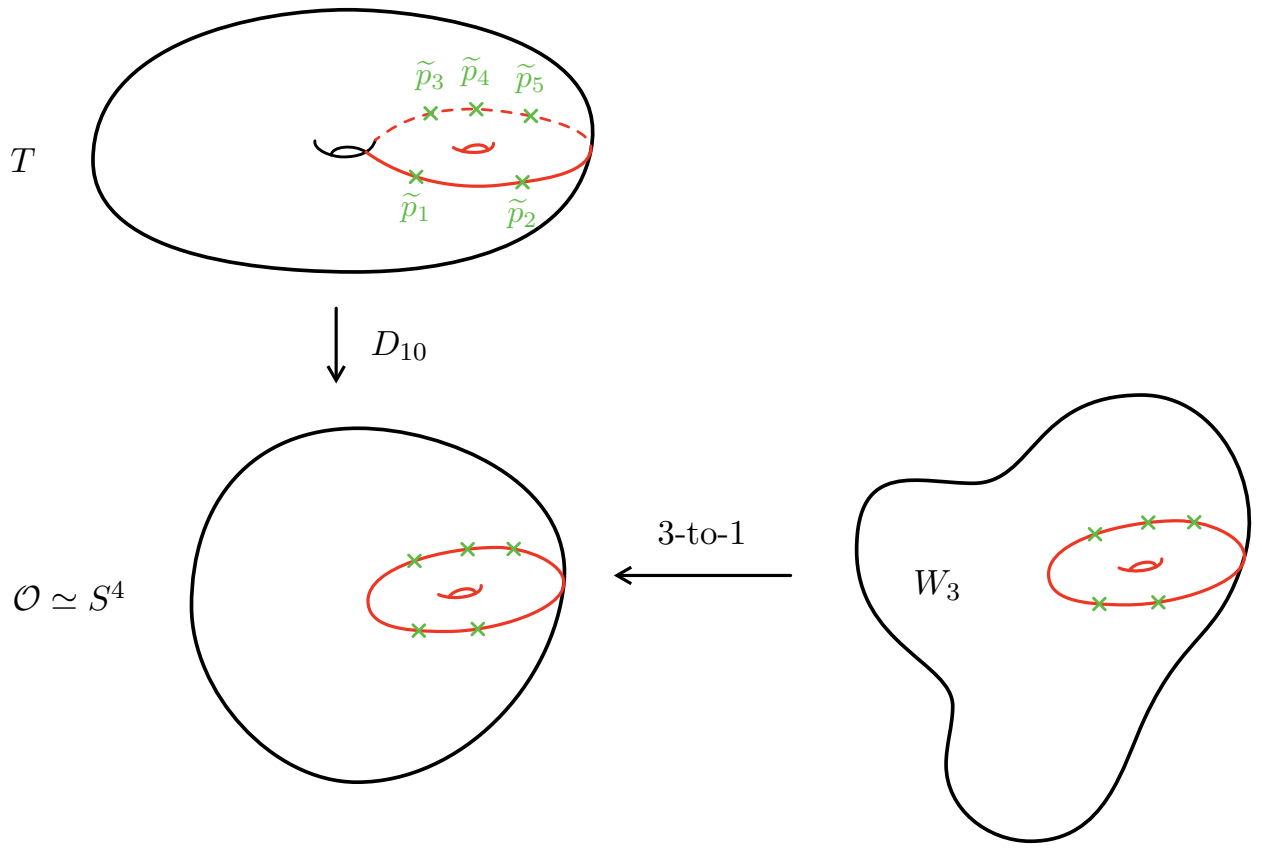

Alexander duality shows that $H_1(\bbS^4 \ssm Y) \cong \bbZ$. This implies that one can take the $n$-fold cyclic branched cover $W_n \to \bbS^4$ branched over $Y$ for any $n \in \bbN$. For $n \ge 3$, $W_n$ becomes a topological space with a flat cone metric having singular set $Y$ and cone angle $n \pi$ over $Y \ssm \{p_j\}$. See \Cref{fig:Branched}.

Above the points $\{p_j\}$, the geometry is much more interesting, and $W_n$ fails to be a manifold at these points. The quotient $\bbS^3 \to D_{10} \bs \bbS^3$ is branched over the figure-eight knot $\calK_8$. Thus the link of $p_j$ in $\calO$ is an elliptic cone structure on $\bbS^3$ with singular set $\calK_8$. The link of the preimage of $p_j$ in $W_n$ is then the $n$-fold branched cover of $\bbS^3$ branched over $\calK_8$.

The relevant case for the geometry of cusped hyperbolic manifolds ends up being the case $n = 3$. Here, the branched cover of $\bbS^3$ over $\calK_8$ is the famous Hantzsche--Wendt manifold, which is the unique flat $3$-manifold that is also a rational homology sphere (cf.\ \Cref{ex:Dehn}). The metric on the link coming from the flat metric on $W_3$ is a spherical metric with cone angle $3 \pi$ along the figure-eight knot. Define
	\[
	F \coloneqq W_3 \ssm \bigcup_{j = 1}^5 \{N(P_j)\}
	\]
for $P_j$ the preimage of $p_j$ and $N(P_j)$ a small open neighborhood, so $F$ is homeomorphic to a compact manifold with boundary homeomorphic to five disjoint copies of the Hantzsche--Wendt manifold. Note that the space obtained by collapsing each boundary component of $F$ to a point is homeomorphic to $W_3$.

\begin{rem}
Recall that the story for the figure-eight knot complement started with an Anosov diffeomorphism of the torus, deleted a fixed point, then took the associated mapping torus. The reader may be a bit confused at this point as to why this construction, which started analogously with a $4$-torus, requires a complicated process involving a dihedral quotient followed by a branched cover. One reason is that, as mentioned in \Cref{rem:Cusps}, ends of complete finite-volume hyperbolic $n$-manifolds have cross-section diffeomorphic to a flat $(n-1)$-manifold.
\begin{itemize}

\item[$\star$] In the $2$-dimensional case, the boundary of a small neighborhood of a fixed point of a surface homeomorphism is a circle. Thus ends of the mapping torus for the surface minus the fixed point have cross-section an orientable circle bundle over a circle, i.e., $2$-torus. Thus cross-sections of the ends are manifolds admitting a Euclidean metric.

\item[$\star$] For a $4$-dimensional manifold, the boundary of a regular neighborhood of a point is the $3$-sphere, which is not flat. The key feature of $W_3$ is that neighborhoods of the five singular points are homeomorphic to the cone on a flat $3$-manifold, namely the Hantzsche--Wendt manifold. Taking the mapping torus of the complement of the singular points then gives a manifold whose ends have cross-section a flat manifold, as required to admit a complete hyperbolic metric of finite volume.

\end{itemize}
In particular, one starting place in trying to generalize Martelli's work to find new cusped hyperbolic $5$-manifolds of finite volume that fiber over $\bbS^1$ would be $4$-dimensional topological spaces whose singular points have neighborhoods that are cones on flat $3$-manifolds.
\end{rem}

\noindent
\emph{Step 4: The Anosov diffeomorphism of the torus}
\noindent

\medskip

Let $\lam$ be the golden ratio. Then $\lam = -(\zeta^2 + \zeta^3)$ is a unit of $\bbZ[\zeta]$, hence
	\[
	\wt{\varphi}(z,w) \coloneqq (\lam z, -\lam^{-1} w)
	\]
preserves $\Lam$ and descends to an automorphism $\wh{\varphi}$ of $T$. Using the fact that $\wh{\varphi}$ preserves $\wh{Y}$ and commutes with $D_{10}$, it can be shown that $\wh{\varphi}$ lifts to an automorphism of $W_3$ that permutes the preimages of $\{p_1, \dots, p_5\}$ with orbits of orders $1$ and $4$.

The horizontal and vertical complex foliations of $\bbC^2$ by the two direct factors $\bbC \times \{w_0\}$ and $\{z_0\} \times \bbC$ are invariant under $\wt{\varphi}$, and thus descend to $\wh{\varphi}$-invariant foliations $\wh{\calF}^u$ and $\wh{\calF}^s$ of $T$, where leaves of $\wh{\calF}^u$ descend from the horizontal foliation and are stretched by $\lam$, and the leaves of $\wh{\calF}^s$ descend from the vertical foliation and are contracted by $\lam^{-1}$. Thus area on $\wh{\calF}^u$ is expanded by $\lam^2$, area on $\wh{\calF}^s$ is contracted by $\lam^{-2}$, and the overall transformation is volume-preserving for the Euclidean local product metric.

Let $\conj{F}$ be the space obtained by collapsing each boundary component of $F$ to a point. These are called the \emph{points at infinity}. Martelli then proves the following.

\begin{thm}[The pseudo-Anosov homeomorphism]\label{thm:MpA}
Under the notation established in this section, the map $\wh{\varphi} \in \Aut(T)$ commutes with $D_{10}$ and then lifts from $\calO$ to a homeomorphism $\varphi : \conj{F} \to \conj{F}$, and the foliations $\wh{\calF}^s$ and $\wh{\calF}^u$ determine singular foliations $\calF^s$ and $\calF^u$ of $\conj{F}$. Then $\varphi$ has the following properties:
\begin{itemize}

\item[$\star$] There is a flat cone structure on $\conj{F}$ with even-dimensional strata that is locally $\mathrm{CAT}(0)$ except possibly at the points at infinity.

\item[$\star$] Each $2k$-stratum is foliated into geodesic flat $k$-manifolds.

\item[$\star$] The closure of a leaf in a $2k$-stratum is locally a union of leaves in some $2h$-strata for some $h \le k$, and every leaf lies locally in the closure of only finitely many higher-dimensional leaves.

\item[$\star$] The foliations $\calF^s$ and $\calF^u$ are orthogonal geodesic foliations.

\item[$\star$] The homeomorphism $\varphi$ of $\conj{F}$ preserves each foliation, acting locally on the leaves of $\calF^u$ (resp.\ $\calF^s$) as a local homothety with factor $\lam$ (resp.\ $\lam^{-1}$).

\end{itemize}
\end{thm}

More generally, let $F$ be an even-dimensional compact manifold, possibly with boundary, $\conj{F}$ be the space obtained by collapsing each boundary component to a point at infinity, $\varphi$ be a self-homeomorphism of $\conj{F}$ preserving the points at infinity, and $\lam > 1$ be a real number. If the quadruple $(F, \conj{F}, \varphi, \lam)$ satisfies the starred conclusions of \Cref{thm:MpA}, then $\varphi$ is called a \emph{pseudo-Anosov homeomorphism} of $F$. This recovers the classical definition for surfaces through \Cref{thm:pAequiv}. Amazingly, analogously to the surface case (perhaps in particular, the example of the figure-eight knot complement in \Cref{ex:8}), the mapping torus for the example in this section is hyperbolizable.

\begin{pf}[Sketch of the second proof of \Cref{thm:FiberThm}]
Consider the mapping torus $M_\varphi$ defined in this section. It certainly fibers over the circle, so what remains is to prove that the interior of $M_\varphi$ admits a complete hyperbolic metric of finite volume.

Similarly to \Cref{fig:8Glue}, Martelli carefully triangulates $T$, $\calO$, and then $\conj{F}$. This requires delicate and complicated analysis of the symmetries of each object. Specifically, he obtains two isomorphic triangulations of $\calO$, lifts them to $\conj{F}$, then connects them through three copies of a \emph{regular ideal hyperbolic cross-polytope} of dimension $5$. Just as in many concrete classical constructions of hyperbolic $3$-manifolds, like with the figure-eight knot complement in \Cref{sec:3D} (also see \cite[\S 14.1]{Mbook}), this allows Martelli to build a complete hyperbolic structure on the interior of $M_\varphi$ with finite volume.
\end{pf}

As noted in \cite{MpA}, this second example is almost certainly homeomorphic to the Ratcliffe--Tschantz manifold \cite{RT2}, which was also shown to be fibered in \cite{IMM}. This amazing result leads to a host of exciting questions and problems for the future. To reiterate some problems scattered throughout \cite{MpA} or suggested within it:

\begin{prob}
Construct new pseudo-Anosov homeomorphisms in even dimensions.
\end{prob}

\begin{prob}
Are there other hyperbolic $5$-manifolds fibered over $\bbS^1$ beyond finite coverings of the known examples? Are there compact examples? What about higher odd dimensions?
\end{prob}

\begin{rem}
As the author was completing edits on a first draft of this article, a hyperbolic $7$-manifold fibering over the circle was announced \cite{Guo} with methods are very similar to that of \cite{IMM}. A later revision upgraded this to infinitely many commensurability classes of examples.
\end{rem}

\begin{prob}
Understand the universal cover of the fiber and the lifts of the foliations $\calF^s$ and $\calF^u$.
\end{prob}

\begin{prob}
Study the entropy of pseudo-Anosov maps in higher dimensions.
\end{prob}

There are hopefully many new discoveries to follow. This survey now turns to the applications of the constructions in this section to geometric group theory.

\section{An abnormal normal subgroup}\label{sec:Hyperbolic}

Hyperbolic groups, first defined by Gromov \cite{Gromov}, are vast generalizations of fundamental groups of closed hyperbolic manifolds. The first observation is that hyperbolic space $\bbH^n$ is a Gromov hyperbolic space: there is a uniform constant $\de \ge 0$ so that if $\Del$ is any geodesic triangle, then every point on one edge of $\Del$ is within $\de$ of a point on the other two edges, and such a triangle is called \emph{$\de$-slim}. A geodesic metric space $X$ is then \emph{Gromov hyperbolic} if there is a uniform $\de$ so that all geodesic triangles are $\de$-slim, and a finitely generated group $\Gam$ is a \emph{hyperbolic group} if its Cayley graph with respect to some (hence any) finite generating set is Gromov hyperbolic with respect to the usual path metric on the graph.

\begin{figure}[ht]
\centering
    \scalebox{.5}{\input{triangular_lattice}}
\caption{From far away, vertices of the Cayley graph under the orbit map are indistinguishable from fundamental domains, making the space and the group coarsely indistinguishable.}\label{fig:Cayley}
\end{figure}
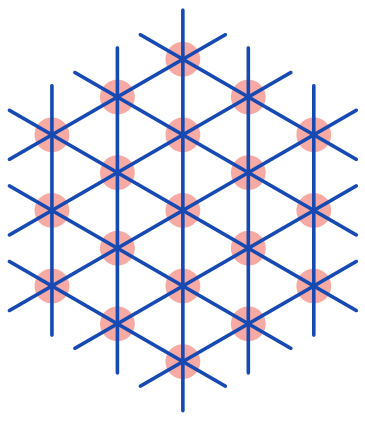

\begin{ex}\label{ex:HypGp}
Let $\Gam$ be the fundamental group of a compact hyperbolic manifold. The orbit map $\gam \mapsto \gam x_0$ by deck transformations at a base point $x_0 \in \bbH^n$ induces a \emph{quasi-isometry} between $\bbH^n$ and the Cayley graph of $\Gam$ with respect to any finite generating set $S$. This means that every point in $\bbH^n$ is uniformly bounded distance from a point in $\Gam \cdot x_0$ and there are constants $K > 1$ and $C > 0$ so that
	\[
	\frac{1}{K} d_{\bbH^n}(\gam_1 x_0, \gam_2 x_0) - C \le \left \|\gam_1^{-1} \gam_2\right\|_S \le K d_{\bbH^n}(\gam_1 x_0, \gam_2 x_0) + C
	\]
for all $\gam_1, \gam_2 \in \Gam$, where $\|\cdot \|_S$ is the word length in the generating set $S$. See \Cref{fig:Cayley}. The reader is encouraged to try to prove that this implies $\Gam$ is a Gromov hyperbolic group.
\end{ex}

In particular, the structure of $\Gam$ as a hyperbolic group comes from realizing it as a cocompact group of isometries of a hyperbolic metric space. What about the subgroups of $\Gam$? The following vague problem in reality has deep connections to many very important problems in geometric topology (e.g., see \cite{Bestvina}).

\begin{prob}
Understand subgroups of hyperbolic groups.
\end{prob}

It ends up that many finitely generated subgroups of hyperbolic groups are themselves hyperbolic. A very important class of examples arises from requiring that the inclusion of Cayley graphs for a subgroup $\Del \le \Gam$ be a quasi-isometric embedding, which leads to the notion of a \emph{quasiconvex subgroup}. Quasiconvex subgroups are also hyperbolic groups for similar reasoning as \Cref{ex:HypGp}. At the polar extreme are infinite index normal subgroups, where the map on Cayley graphs can be very badly distorted with respect to the given metrics. For closed hyperbolic $3$-manifolds, there are two canonical examples exhibiting the two behaviors:
\begin{itemize}

\item[$\star$] If $T \to M$ is a properly embedded totally geodesic surface, meaning that any lift to a map on universal coverings is a totally geodesic embedding of $\bbH^2$ into $\bbH^3$, then $\pi_1(T)$ injects into $\pi_1(M)$ as a quasiconvex subgroup.

\item[$\star$] If $F \to M$ is a fiber of a fibration over $\bbS^1$, then $\pi_1(F)$ again injects into $\pi_1(M)$ but is not quasiconvex.

\end{itemize}
In the fibered case, $\pi_1(F)$ is abstractly a hyperbolic group, but that structure is not inherited from $\pi_1(M)$ via the inclusion.

There are many known constructions of `bad' subgroups of hyperbolic groups, like infinitely generated normal free groups, and kernels of maps onto $\bbZ$ with finitely generated but not finitely presented kernel. Indeed, one can use the Bestvina--Brady Morse theory \cite{BestvinaBrady} mentioned in \Cref{sec:Coxeter} to achieve this (e.g., see \cite{MaZheng}). Until the breakthrough by Italiano, Martelli, and Migliorini, there was no known subgroup of a hyperbolic group that is \emph{finite type}, meaning it is the fundamental group of a finite aspherical simplicial complex, that was not also a hyperbolic group. However, their fibered hyperbolic $5$-manifold is not immediately relevant to this problem, since, despite its fundamental group acting on $\bbH^5$ with finite volume quotient, the $5$-manifold does not have hyperbolic fundamental group in the sense of Gromov.

In fact, the only obstruction to the fundamental group of a cusped hyperbolic $n$-manifold being Gromov hyperbolic for $n \ge 3$ is a finite collection of conjugacy classes of subgroups all isomorphic to the fundamental group of the cusp cross-sections described in \Cref{rem:Cusps}: the topological ends of a finite-volume hyperbolic manifold $M$ are diffeomorphic to a Euclidean $(n-1)$-manifold times $[0,\infty)$. The inclusion on fundamental groups is injective, hence the Bieberbach theorems imply that $\pi_1(M)$ contains a conjugacy class canonically associated with each topological end whose representatives contain $\bbZ^{n-1}$ as a finite index subgroup.

One feature of hyperbolic groups is that they exhibit a group-theoretic analogue of the fact that closed negatively curved manifolds do not contain flat planes: If $\Gam$ is a Gromov hyperbolic group, then it has no subgroup isomorphic to $\bbZ^2$ \cite[\S 8.5M]{Gromov}. In particular, the fundamental group of a compact hyperbolic manifold without boundary is a hyperbolic group, but a cusped hyperbolic manifold of dimension $n \ge 3$ does not have hyperbolic fundamental group. Thus the fibered hyperbolic $5$-manifold from \Cref{sec:Fiber5} and the fiber both have fundamental group that is not Gromov hyperbolic, since the cusps introduce higher-rank free abelian subgroups of each.

As mentioned in \Cref{ex:Dehn}, topological Dehn filling in the $3$-manifold case glues a solid torus onto each cusp cross-section of the $3$-manifold to produce a compact manifold. Thurston famously proved that, away from a finite collection of filling slopes for each boundary component, one obtains a closed hyperbolic manifold \cite[Cor.\ 15.1.2]{Mbook}. The fundamental group of the filling, a quotient of the original fundamental group of the cusped manifold, is then an infinite Gromov hyperbolic group. There is a vast generalization called \emph{relatively hyperbolic Dehn filling} that applies to a cusped hyperbolic $5$-manifold $M$ of finite volume as a very special case. If all essential curves in the cusps of $M$ are sufficiently long in the induced Euclidean metric, choose subgroups $N_j$ of each peripheral subgroup $\Del_j$ associated with a cusp so that $\Del_j / N_j \cong \bbZ$, and let $N$ be the normal subgroup of $\pi_1(M)$ generated by all the $N_j$. Then the quotient $\pi_1(M) / N$ is an infinite Gromov hyperbolic group. See \cite{Osin, GrovesManning}.

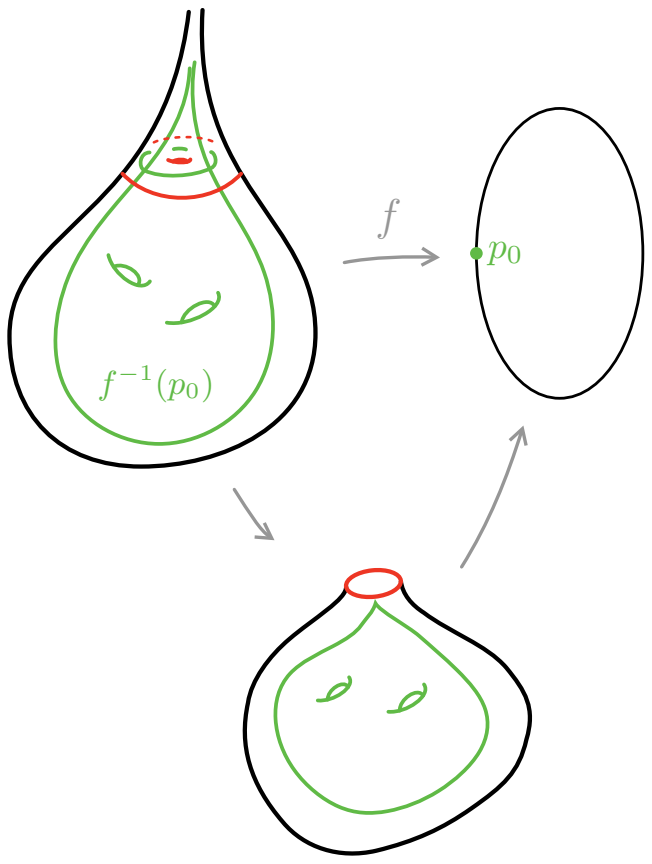
\begin{figure}[ht]
\centering
    \scalebox{.7}{\input{cusp_fiber_map_revised}}
\caption{Coning off the cusps and preserving the fibration}\label{fig:ConeFiber}
\end{figure}

Performing this operation with the appropriate care leads to a pair of exact sequences
	\[
	\begin{tikzcd}
	1 \arrow[r] & \pi_1(F) \arrow[r] \arrow[d] & \pi_1(M) \arrow[r] \arrow[d] & \bbZ \arrow[r] \arrow[d] & 1 \\
	1 \arrow[r] & \Del \arrow[r] & \Lam \arrow[r] & \bbZ \arrow[r] & 1
	\end{tikzcd}
	\]
with $\Lam$ a hyperbolic group and $\Del$ of finite type. Specifically, Italiano, Martelli, and Migliorini find a finite cover $M^\prime$ of their initial fibered manifold that has $40$ cusps all diffeomorphic to a $4$-torus times a ray. Chopping off the ends gives a compact manifold $\conj{M}^\prime$ with boundary a union of tori and whose interior is homeomorphic to the original $M^\prime$. The fibration of $\conj{M}^\prime$ can be chosen to induce a fibration of each boundary $4$-torus over $\bbS^1$ with fiber a $3$-torus. See \Cref{fig:ConeFiber}.

\begin{pf}[Sketch of the proof of \Cref{cor:NonHyp}]
Consider the manifold $\conj{M}^\prime$ with boundary constructed from \Cref{thm:FiberThm} in this section via the first construction in \Cref{sec:Fiber5}. After possibly replacing $\conj{M}^\prime$ with a further finite cover compatible with the hypotheses of hyperbolic Dehn filling relative to the conjugacy classes of $\bbZ^4$ subgroups associated with each boundary component, let $\wh{M}^\prime$ be the space obtained by crushing each $3$-torus fiber to a point. This crushes each torus boundary component to a circle. Italiano, Martelli, and Migliorini then show that $\wh{M}^\prime$ is aspherical with $G \coloneqq \pi_1(\wh{M}^\prime)$ Gromov hyperbolic and torsion-free. Moreover, $\wh{M}^\prime$ has a fibration over $\bbS^1$ induced from $\conj{M}^\prime$. See \Cref{fig:ConeFiber}.

Since $\wh{M}^\prime$ has aspherical universal cover, the fiber $\wh{F}$ of its fibration is also a finite aspherical complex. Indeed, the cover of $\wh{M}^\prime$ associated with the kernel $H$ of the homomorphism $G \to \bbZ$ induced by the fibration is homeomorphic to $\wh{F} \times \bbR$, which has aspherical universal cover and is homotopy equivalent to $\wh{F}$. Then $\wh{F}$ is a finite complex by construction, so $H$ is of finite type.

It remains to explain why $H$ cannot be hyperbolic, which is intimately tied to the structure theory for automorphism groups of hyperbolic groups. It ends up that surface groups are very special among hyperbolic groups. The monodromy of the fibration of $\wh{M}^\prime$ over $\bbS^1$ induces an action of $\pi_1(\bbS^1) \cong \bbZ$ on $H$, which is technically only well-defined up to inner automorphisms (i.e., the automorphisms induced by conjugation by some element). Hyperbolicity of $G$ implies this determines an infinite-order element of the outer automorphism group $\Out(H) \coloneqq \Aut(H) / \Inn(H)$ of automorphisms modulo inner automorphisms; indeed, if not one can construct a $\bbZ^2$ subgroup of $G$.

Structure theory for automorphism groups of hyperbolic groups implies that if $H$ is also hyperbolic, it would admit a nontrivial splitting as a free product with amalgamation over a cyclic subgroup or as an HNN extension \cite[Cor.\ 1.3]{BestvinaFeighn}. Some relatively simple group cohomology calculations, using the fact that $G$ and $H$ are the fundamental groups of aspherical pseudo-manifolds of dimensions $5$ and $4$, respectively, prove that this is impossible \cite[Prop.\ 24]{IMM}. Thus $H$ cannot be a hyperbolic group.
\end{pf}

The \emph{Baumslag--Solitar groups} are
	\[
	\mathrm{BS}(m,n) \coloneqq \left\langle x, t\ |\ t x^m t^{-1} = x^n \right\rangle
	\]
for nonzero $m,n \in \bbZ$. The fact that no hyperbolic group can contain $\bbZ^2$ is a consequence of the more general fact that centralizers of infinite subgroups $\langle \gam \rangle$ of hyperbolic groups are virtually cyclic. The reader is left to check that this also prohibits Baumslag--Solitar subgroups. Remarkably, nonhyperbolic groups of finite type not containing any $\mathrm{BS}(m,n)$ subgroups proved elusive until now.

\begin{pf}[Sketch of the proof of \Cref{cor:BS}]
Consider the pair $(G,H)$ used to prove \Cref{cor:NonHyp}. Then $H$ is finite type and, being a subgroup of a hyperbolic group, has no Baumslag--Solitar subgroups.
\end{pf}

Finally, this survey turns to the more recent remarkable further advance that Martelli made with the pseudo-Anosov proof of \Cref{thm:FiberThm}.

\section{A cat(0)strophic failure to contain $\bbZ^2$}\label{sec:CAT0}

This section relies quite a bit on the insights and intuition hopefully conveyed in \Cref{sec:Hyperbolic}. 

\begin{figure}[ht]
\centering
    \scalebox{.7}{\input{curved_triangle_map}}
\caption{A triangle in a $\mathrm{CAT}(0)$ space and its Euclidean comparison triangle.}\label{fig:CAT0}
\end{figure}
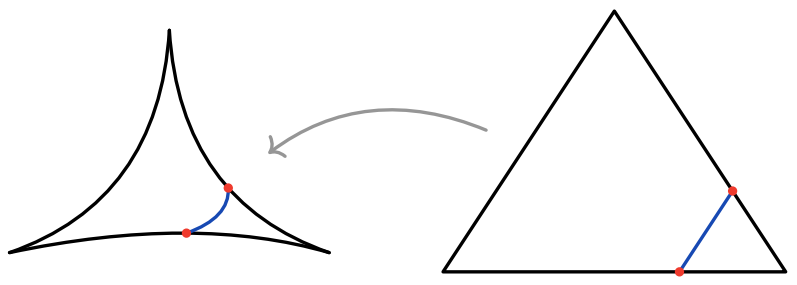

Just as Gromov hyperbolic metric spaces from \Cref{sec:Hyperbolic} are constructed using the geometry of geodesic triangles, the $\mathrm{CAT}(\kappa)$ condition on a geodesic metric space $(X, d)$ comes from comparison of triangles in $X$ with those in a simply connected space with constant curvature $\kappa$. In particular, let $\Del$ be a geodesic triangle in $X$ with side lengths $(a,b,c)$ and $\Del_0$ be the Euclidean triangle in $\bbR^2$ with those same side lengths. Then $(X, d)$ is $\mathrm{CAT}(0)$ if there is a comparison map $c_\Del : \Del_0 \to \Del$ realizing a distance-preserving bijection between individual sides so that
	\[
	d(c_\Del(x_1), c_\Del(x_2)) \leq |x_1 - x_2|
	\]
for all $x_1, x_2 \in \Del_0$. In other words, distances between a pair of points on $\Del$ are at most the distances between points on the \emph{comparison triangle} in $\bbR^2$. See \Cref{fig:CAT0}.
More generally, a space is $\mathrm{CAT}(\kappa)$ if it satisfies an analogous property with respect to a comparison triangle in the unique complete, simply connected $2$-manifold $M_\kappa$ of constant sectional curvature $\kappa \in \bbR$ for all triangles in $X$ of perimeter bounded by twice the diameter of $M_\kappa$. Thus being $\mathrm{CAT}(1)$ compares with triangles on the $2$-sphere of radius one. A space that is $\mathrm{CAT}(\kappa)$ is $\mathrm{CAT}(\kappa^\prime)$ for all $\kappa^\prime \ge \kappa$, so $\mathrm{CAT}(0)$ spaces form a very important class of nonpositively curved complexes.

Part of the motivation for this section is asking for a sort of converse to the \emph{flat torus theorem}. This was originally due to Gromoll--Wolf and Lawson--Yau in the setting of compact real analytic Riemannian manifolds of nonpositive sectional curvature \cite{GromollWolf, LawsonYau}: if such a manifold $M$ contains a free abelian subgroup of its fundamental group of rank $k$, then there is a totally geodesic immersion of a flat $k$-torus in $M$. This result now has a number of $\mathrm{CAT}(0)$ generalizations.

\begin{thm}[Flat torus theorem]\label{thm:FlatTorus}
Suppose $\Gam$ acts properly by semisimple isometries on a $\mathrm{CAT}(0)$ space $X$ and $A \le \Gam$ is a free abelian subgroup of rank $r \ge 1$. Then the subset $\mathrm{Min}(A)$ of $X$ along which every nontrivial element of $A$ has minimal translation distance is nonempty and splits as a product $Y \times \bbE^r$ with each $A \bs (\{y\} \times \bbE^r)$ a flat torus.
\end{thm}

Note that the semisimple hypothesis is necessary, for example since $\bbZ^2$ can act on $\bbH^3$ discretely by parabolic isometries. In a similar vein, there is Gromov's characterization of hyperbolicity of proper cocompact $\mathrm{CAT}(0)$ spaces by the absence of flats of rank two \cite[\S 4.1]{Gromov}.

The interest in \Cref{thm:Flat} is in part regarding whether or not there is any sort of converse to \Cref{thm:FlatTorus}. For example, if $M$ is a compact real analytic manifold of nonpositive sectional curvature whose universal cover contains an $r$-dimensional flat subspace, then Bangert and Schroeder showed that it contains an immersed torus of rank $r$ \cite{BangertSchroeder}, which leads to a free abelian subgroup of $\pi_1(M)$ of rank $r$. The proof of \Cref{thm:Flat} shows that one only needs to consider very small modifications of manifolds with finitely many mild singularities to find examples where the flat torus theorem has no converse.

Gromov's \emph{link condition} \cite[\S 4.2]{Gromov} says that a finite piecewise-Euclidean complex is nonpositively curved if and only if vertex links are $\mathrm{CAT}(1)$. Unfortunately, the coning-off of the fiber $F$ of Martelli's fibration does not satisfy this condition. This can be seen, for instance, by finding closed local geodesics in the links of the vertices at infinity that have length shorter than $2 \pi$. Fortunately there is a finite cover $F_1 \to F$ of the fiber, induced by a cover of the mapping torus with all boundary components $4$-tori, where this obstruction disappears and the coning-off $\conj{F}_1$ obtained by compactifying each end with a point admits a locally $\mathrm{CAT}(0)$ metric.

\begin{pf}[Sketch of the proof of \Cref{thm:Flat}]
One can moreover construct the cover $\conj{F}_1$ so that shortest essential geodesic curves in disjoint cusp cross-sections in the associated mapping torus have length greater than $2 \pi$ in the cross-section's Euclidean metric. A theorem of Fujiwara and Manning \cite{FujiwaraManning} then implies that the induced mapping torus of $\conj{F}_1$ over $\bbS^1$ is locally $\mathrm{CAT}(-1)$, hence its fundamental group contains no $\bbZ^2$ subgroup. In particular, neither does the subgroup $\pi_1(\conj{F}_1)$, which is the fundamental group of a compact locally $\mathrm{CAT}(0)$ complex. As in \Cref{sec:Hyperbolic}, $\pi_1(\conj{F}_1)$ cannot be a hyperbolic group. The universal cover admits a proper action with compact quotient, so it contains a flat plane \cite[\S 4.1]{Gromov}.
\end{pf}

\begin{rem}
While easy to state, the necessary details for checking link conditions require around $30$ pages of delicate estimates and computer-assisted proofs.
\end{rem}

Some interesting questions about the fiber are left open by \cite{MpA}, whose introduction contains a number of interesting questions for further study. For three examples relevant to this section:
\begin{itemize}

\item[$\star$] \emph{Does the compact fiber $F$ also admit a locally $\mathrm{CAT}(0)$ metric?}

\item[$\star$] \emph{Does the interior of the fiber have universal cover homeomorphic to $\bbR^4$?}

\item[$\star$] \emph{Develop better general technology for showing a $3$-dimensional complex is $\mathrm{CAT}(1)$.}

\end{itemize}
While Martelli and his collaborators make some remarkable strides, fortunately for us all, there is still much exploration, discovery, and work to be done.

\section*{Acknowledgments}
The author was partially supported by NSF grant DMS-2506896, and thanks Bruno Martelli for looking over an early draft. No AI was used in either the design or composition of this article. ChatGPT was used to convert the author's hand-drawn figures into tikz code and for a first level copyedit once a near-final draft was completed.

\bibliographystyle{plainurl}
\bibliography{MartelliNotes}

\end{document}

%% file: circle_bundle_diagram.tex

\definecolor{core}{RGB}{230,58,43}
\definecolor{fiber}{RGB}{153,153,153}


\begin{tikzpicture}[
  x=1cm,y=1cm,
  line cap=round,line join=round,
  outline/.style={black,line width=.85pt},
  core curve/.style={core,line width=1pt},
  fiber curve/.style={fiber,line width=.85pt},
  map arrow/.style={-{Stealth[length=2.4mm,width=1.7mm]},
                    line width=.8pt},
  every node/.style={inner sep=2pt}
]

\begin{scope}[shift={(0,3.05)}]
  \draw[outline]
    (2.55,1.33) .. controls (3.08,1.66) and (3.48,2.07) .. (3.78,2.45);
  \draw[outline]
    (3.20,.80) .. controls (3.73,.81) and (4.24,1.26) .. (4.79,2.02);
  \draw[outline]
    (3.82,2.57) .. controls (4.34,3.28) and (5.03,3.91) .. (5.48,3.88);
  \draw[outline]
    (4.94,2.29) .. controls (5.32,2.83) and (5.69,3.25) .. (5.99,3.07);

  \draw[core curve]
    (2.74,1.03) .. controls (3.17,1.16) and (3.57,1.42) .. (3.80,1.73)
    .. controls (4.34,2.49) and (4.89,3.06) .. (5.42,3.36)
    .. controls (5.61,3.47) and (5.72,3.48) .. (5.85,3.45);

  \path[fill=white]
    (3.83,2.57)
    .. controls (3.48,2.75) and (3.24,2.85) .. (3.04,2.81)
    .. controls (2.60,2.75) and (2.13,2.29) .. (1.86,1.88)
    .. controls (1.54,1.40) and (1.58,.94) .. (2.02,.80)
    .. controls (2.31,.71) and (2.80,.81) .. (3.20,.80)
    .. controls (2.77,.86) and (2.53,1.00) .. (2.55,1.33)
    .. controls (2.58,1.88) and (3.03,2.52) .. (3.78,2.45)
    -- cycle;
  \draw[outline]
    (3.83,2.57)
    .. controls (3.48,2.75) and (3.24,2.85) .. (3.04,2.81)
    .. controls (2.60,2.75) and (2.13,2.29) .. (1.86,1.88)
    .. controls (1.54,1.40) and (1.58,.94) .. (2.02,.80)
    .. controls (2.31,.71) and (2.80,.81) .. (3.20,.80);
  \draw[outline]
    (3.20,.80) .. controls (2.77,.86) and (2.53,1.00) .. (2.55,1.33)
    .. controls (2.58,1.88) and (3.03,2.52) .. (3.78,2.45);
  \draw[core curve]
    (3.79,2.53) .. controls (3.51,2.59) and (3.29,2.61) .. (3.08,2.58)
    .. controls (2.68,2.51) and (2.31,2.07) .. (2.15,1.69)
    .. controls (1.94,1.22) and (2.12,.86) .. (2.60,.98);

  \def\foregroundsheet{
    (3.78,2.45)
    .. controls (4.30,2.38) and (5.29,2.16) .. (5.70,2.36)
    .. controls (6.20,2.58) and (6.18,3.53) .. (5.48,3.88)
    .. controls (5.92,3.85) and (6.48,3.34) .. (6.70,2.98)
    .. controls (7.01,2.48) and (6.84,2.09) .. (6.34,1.93)
    .. controls (5.67,1.71) and (4.52,2.04) .. (3.78,2.45)
    -- cycle
  }
  \path[fill=white] \foregroundsheet;

  \begin{scope}
    \clip \foregroundsheet;
    \draw[fiber curve]
      (5.34,2.70) -- (5.52,2.30)
      .. controls (5.61,2.10) and (5.72,1.96) .. (5.82,1.87)
      -- (6.02,1.69);
    \draw[fiber curve]
      (5.47,2.81) -- (5.69,2.35)
      .. controls (5.80,2.12) and (5.95,1.96) .. (6.09,1.88)
      -- (6.37,1.72);
    \draw[fiber curve]
      (5.60,2.90) -- (5.84,2.46)
      .. controls (5.96,2.24) and (6.13,2.09) .. (6.29,2.01)
      -- (6.61,1.85);
    \draw[fiber curve]
      (5.66,2.94) -- (5.96,2.62)
      .. controls (6.11,2.46) and (6.34,2.31) .. (6.57,2.20)
      -- (7.03,1.98);
    \draw[fiber curve]
      (5.67,3.02) -- (6.03,2.80)
      .. controls (6.21,2.69) and (6.45,2.62) .. (6.67,2.58)
      -- (7.11,2.50);
    \draw[fiber curve]
      (5.71,3.12) -- (6.05,2.98)
      .. controls (6.22,2.91) and (6.45,2.87) .. (6.66,2.85)
      -- (7.08,2.81);
  \end{scope}

  \draw[core curve]
    (4.25,2.30) .. controls (4.73,2.12) and (5.30,1.99) .. (5.77,2.18)
    .. controls (6.20,2.34) and (6.45,2.73) .. (6.43,3.27);
  \draw[outline]
    (3.78,2.45)
    .. controls (4.30,2.38) and (5.29,2.16) .. (5.70,2.36)
    .. controls (6.20,2.58) and (6.18,3.53) .. (5.48,3.88);
  \draw[outline]
    (5.48,3.88)
    .. controls (5.92,3.85) and (6.48,3.34) .. (6.70,2.98)
    .. controls (7.01,2.48) and (6.84,2.09) .. (6.34,1.93)
    .. controls (5.67,1.71) and (4.52,2.04) .. (3.78,2.45);
  \fill (6.163406,2.441991) circle[radius=1.55pt];
  \node[font=\scriptsize,anchor=west,inner sep=0pt,
        xshift=3pt,yshift=1pt] at (6.163406,2.441991) {$\hat{x}$};
\end{scope}

\draw[core curve]
  (4.60,2.00)
  .. controls (4.95,2.48) and (4.98,3.02) .. (5.72,3.03)
  .. controls (6.40,3.04) and (6.90,2.55) .. (6.76,1.93)
  .. controls (6.63,1.39) and (5.93,1.29) .. (5.31,1.57)
  .. controls (5.00,1.71) and (4.83,1.83) .. (4.60,2.00)
  .. controls (4.11,2.38) and (3.42,2.71) .. (2.98,2.17)
  .. controls (2.51,1.58) and (2.56,.85) .. (3.12,.80)
  .. controls (3.71,.74) and (4.25,1.52) .. (4.60,2.00);
\draw[core curve,
      preaction={draw=white,line width=4.5pt,line cap=butt}]
  (5.31,1.57)
  .. controls (5.00,1.71) and (4.83,1.83) .. (4.60,2.00)
  .. controls (4.11,2.38) and (3.42,2.71) .. (2.98,2.17);

\draw[fiber curve] (6.65,2.34) .. controls (6.72,2.37) and (6.78,2.36) .. (6.84,2.33);
\draw[fiber curve] (6.49,1.66) .. controls (6.52,1.56) and (6.58,1.51) .. (6.66,1.49);
\fill (6.76,1.93) circle[radius=1.55pt];
\node[anchor=west,inner sep=0pt,xshift=3pt] at (6.76,1.93) {$x$};

\node at (.85,5.20) {$M$};
\node at (.85,1.45) {$\mathbb{S}^{1}$};
\draw[map arrow] (.85,4.78) -- (.85,2.00);
\draw[map arrow] (4.50,3.67) -- node[right=4pt] {$p$} (4.50,2.55);

\draw[map arrow,black] (7.10,5.46) -- (8.65,5.46);
\node (chart) at (10.35,5.46)
  {${\color{core}(\theta_1,\theta_2)}\times
     {\color{fiber}[-1,1]}$};
\node (zero) at (10.35,1.85)
  {${\color{core}(\theta_1,\theta_2)}\times
     {\color{fiber}\{0\}}$};
\draw[map arrow] (10.35,4.92) -- (10.35,2.42);

\end{tikzpicture}


%% file: klein_bottle_gluing.tex
\usetikzlibrary{patterns,patterns.meta,calc}

\definecolor{core}{RGB}{230,58,43}
\definecolor{fiber}{RGB}{153,153,153}
\definecolor{gluing}{RGB}{31,77,181}


\begin{tikzpicture}[
  x=1cm,y=1cm,
  line cap=round,line join=round,
  outline/.style={black,line width=.9pt},
  core curve/.style={core,line width=1pt},
  hidden outline/.style={fiber,line width=.9pt},
  hidden core/.style={core!65!white,line width=1pt},
  marked point/.style={draw=none,fill=gluing},
  identification/.style={gluing,line width=1pt},
  map arrow/.style={black,line width=.85pt,
    -{Stealth[length=2.4mm,width=1.7mm]}},
  flow arrow/.style={fiber,line width=.8pt,
    -{Stealth[length=1.7mm,width=1.3mm]}}
]

\draw[outline] (0,3.00) rectangle (4.40,6.20);
\foreach \i in {1,...,5} {
  \pgfmathsetmacro{\xx}{4.40*\i/6}
  \draw[flow arrow] (\xx,5.95) -- (\xx,4.79);
  \draw[flow arrow] (\xx,3.25) -- (\xx,4.41);
}
\draw[core curve] (0,4.60) -- (4.40,4.60);
\fill[marked point] (0,4.60) circle[radius=1.6pt];
\fill[marked point] (4.40,4.60) circle[radius=1.6pt];

\foreach \yy in {3.00,6.20} {
  \draw[identification]
    (2.30,{\yy+.105}) -- (2.20,\yy) -- (2.30,{\yy-.105});
}
\foreach \yy in {3.80,5.40} {
  \draw[identification]
    (-.105,{\yy+.10}) -- (0,\yy) -- (.105,{\yy+.10});
  \draw[identification]
    (4.295,{\yy-.10}) -- (4.40,\yy) -- (4.505,{\yy-.10});
}

\begin{scope}[shift={(7.05,4.60)}]

  \draw[hidden outline]
    (.82,.35)
    .. controls (1.12,.31) and (1.56,.35) .. (1.97,.32)
    .. controls (2.65,.27) and (3.08,-.08) .. (3.45,-.49);
  \draw[hidden outline]
    (.78,-.53)
    .. controls (1.12,-.37) and (1.55,-.18) .. (1.91,-.18)
    .. controls (2.50,-.18) and (3.00,-.30) .. (3.21,-.66);

  \draw[hidden core]
    (1.008749,-.128807)
    .. controls (1.025592,-.129597) and (1.042680,-.13) .. (1.06,-.13)
    .. controls (1.34,-.07) and (1.62,.06) .. (1.91,.02)
    .. controls (2.57,-.03) and (3.02,-.12) .. (3.32,-.62);

  \draw[core curve,line cap=butt]
    (3.32,-.62)
    .. controls (3.48,-.91) and (4.07,-.94) .. (4.47,-.81)
    .. controls (4.83,-.70) and (4.95,-.43) .. (4.86,-.07)
    .. controls (4.78,.28) and (4.48,.34) .. (4.13,.34)
    .. controls (3.56,.34) and (3.30,.33) .. (2.90,.47)
    .. controls (2.29,.67) and (1.81,.82) .. (1.20,.82)
    .. controls (.85,.82) and (.47,.68) .. (.40,.40)
    .. controls (.332756,.140628) and (.597726,-.109515) .. (1.008749,-.128807);

  \draw[outline]
    (.05,-.10)
    .. controls (.03,.48) and (.35,1.05) .. (.77,1.25)
    .. controls (1.21,1.46) and (1.74,1.30) .. (2.17,1.04)
    .. controls (2.54,.82) and (3.04,.96) .. (3.54,.93)
    .. controls (4.08,.90) and (4.66,.82) .. (4.87,.44)
    .. controls (5.13,-.01) and (5.16,-.45) .. (4.78,-.72)
    .. controls (4.45,-.98) and (4.05,-1.05) .. (3.62,-.97)
    .. controls (3.39,-.93) and (3.27,-.85) .. (3.21,-.66);

  \draw[outline]
    (.05,-.10)
    .. controls (.03,-.60) and (.31,-1.03) .. (.71,-1.18)
    .. controls (1.15,-1.35) and (2.00,-1.29) .. (2.62,-1.00)
    .. controls (2.88,-.88) and (3.13,-.71) .. (3.41,-.55)
    .. controls (3.72,-.38) and (4.00,-.26) .. (4.28,-.23)
    .. controls (4.53,-.20) and (4.71,-.25) .. (4.71,-.45)
    .. controls (4.71,-.64) and (4.38,-.80) .. (4.08,-.76)
    .. controls (3.82,-.73) and (3.64,-.65) .. (3.45,-.49);

  \draw[outline,
        preaction={draw=white,line width=3pt,line cap=butt}]
    (2.62,-1.00)
    .. controls (2.88,-.88) and (3.13,-.71) .. (3.41,-.55)
    .. controls (3.72,-.38) and (4.00,-.26) .. (4.28,-.23);

  \draw[outline]
    (.80,.35)
    .. controls (.64,.36) and (.55,.13) .. (.55,-.12)
    .. controls (.55,-.38) and (.60,-.58) .. (.75,-.54)
    .. controls (.91,-.50) and (1.02,-.25) .. (1.02,.02)
    .. controls (1.02,.27) and (.95,.36) .. (.80,.35)
    -- cycle;

  \draw[core curve]
    (.40,.40)
    .. controls (.3419,.1759) and (.531804,-.041311) .. (.849637,-.108687);

  \fill[marked point] (4.86,-.07) circle[radius=1.55pt];
\end{scope}

\draw[core curve] (0,.85) -- (4.40,.85);
\fill[marked point] (0,.85) circle[radius=1.6pt];
\fill[marked point] (4.40,.85) circle[radius=1.6pt];

\draw[core curve] (9.70,.85) circle[radius=1cm];
\fill[marked point] (10.70,.85) circle[radius=1.6pt];

\draw[map arrow] (4.95,4.60) -- (6.55,4.60);
\draw[map arrow] (2.20,2.60) -- (2.20,1.55);
\draw[map arrow] (9.70,2.90) -- (9.70,2.10);
\draw[map arrow] (4.95,.85) -- (7.95,.85);

\end{tikzpicture}


%% file: mapping_torus_diagram.tex
\usetikzlibrary{patterns,patterns.meta,calc}

\definecolor{gluingred}{RGB}{230,58,43}
\definecolor{pointblue}{RGB}{31,77,181}


\begin{tikzpicture}[
  x=1.10cm,y=1.10cm,
  line cap=round,line join=round,
  outline/.style={black,line width=.9pt},
  quotient arrow/.style={black,line width=.85pt,
    -{Stealth[length=2.4mm,width=1.7mm]}},
  gluing arrow/.style={gluingred,line width=1pt,
    -{Stealth[length=2.0mm,width=1.4mm]}},
  every node/.style={inner sep=2pt}
]

\def\surfaceoutline{
  (0,1.7)
  .. controls (0.068941,1.7) and (0.14011,1.68047) .. (0.216884,1.642074)
  .. controls (0.293657,1.603677) and (0.37628,1.54642) .. (0.449016,1.472243)
  .. controls (0.521752,1.398067) and (0.58249,1.306983) .. (0.611972,1.202082)
  .. controls (0.641455,1.09718) and (0.638311,0.978477) .. (0.609579,0.85)
  .. controls (0.580847,0.721523) and (0.528222,0.58329) .. (0.482834,0.439992)
  .. controls (0.437446,0.296694) and (0.401981,0.148353) .. (0.395,0)
  .. controls (0.388019,-0.148353) and (0.409538,-0.296694) .. (0.442834,-0.439992)
  .. controls (0.47613,-0.58329) and (0.518547,-0.721523) .. (0.540297,-0.85)
  .. controls (0.562048,-0.978477) and (0.561455,-1.09718) .. (0.531972,-1.202082)
  .. controls (0.50249,-1.306983) and (0.445489,-1.398067) .. (0.379734,-1.472243)
  .. controls (0.313979,-1.54642) and (0.241565,-1.603677) .. (0.176884,-1.642074)
  .. controls (0.112202,-1.68047) and (0.054978,-1.7) .. (0,-1.7)
  .. controls (-0.054978,-1.7) and (-0.109633,-1.68047) .. (-0.169515,-1.642074)
  .. controls (-0.229397,-1.603677) and (-0.294792,-1.54642) .. (-0.352234,-1.472243)
  .. controls (-0.409676,-1.398067) and (-0.457089,-1.306983) .. (-0.476972,-1.202082)
  .. controls (-0.496855,-1.09718) and (-0.487861,-0.978477) .. (-0.457797,-0.85)
  .. controls (-0.427733,-0.721523) and (-0.378298,-0.58329) .. (-0.340203,-0.439992)
  .. controls (-0.302107,-0.296694) and (-0.278019,-0.148353) .. (-0.285,0)
  .. controls (-0.291981,0.148353) and (-0.330015,0.296694) .. (-0.380203,0.439992)
  .. controls (-0.43039,0.58329) and (-0.490034,0.721523) .. (-0.527079,0.85)
  .. controls (-0.564124,0.978477) and (-0.576855,1.09718) .. (-0.556972,1.202082)
  .. controls (-0.537089,1.306983) and (-0.485939,1.398067) .. (-0.421516,1.472243)
  .. controls (-0.357093,1.54642) and (-0.281489,1.603677) .. (-0.209515,1.642074)
  .. controls (-0.137541,1.68047) and (-0.068941,1.7) .. (0,1.7)
  -- cycle
}

\draw[outline] (0,1.70) -- (3.80,1.70);
\draw[outline] (0,-1.70) -- (3.80,-1.70);

\foreach \xx in {0,3.80} {
  \begin{scope}[shift={(\xx,0)}]
    \draw[outline,fill=white] \surfaceoutline;
    \foreach \yy in {1.00,-.75} {
      \begin{scope}[shift={(0,\yy)}]
        \draw[outline,line width=.8pt]
          (0,.21)
          .. controls (-.025,.23) and (-.0315,.12) .. (-.028,.055)
          .. controls (-.021,-.075) and (.030,-.19) .. (.085,-.205);
        \draw[outline,line width=.8pt]
          (-.028,.055)
          .. controls (.045,.035) and (.095,-.12) .. (.037660,-.166795);
      \end{scope}
    }
  \end{scope}
}

\node at (1.90,.03) {$T\times[0,1]$};
\draw[quotient arrow] (5.60,0) -- (6.45,0);
\node[anchor=west] at (6.60,0) {$M_{\varphi}$};

\draw[gluing arrow]
  (-.34,-1.32)
  .. controls (-.70,-1.33) and (-.73,-1.92) .. (-.20,-2.12)
  .. controls (.38,-2.34) and (1.23,-2.26) .. (1.93,-2.18)
  .. controls (3.08,-2.05) and (4.71,-1.88) .. (5.07,-1.12)
  .. controls (5.43,-.35) and (4.78,-.10) .. (3.94,.05);
\node[text=gluingred] at (1.70,-1.94) {$\varphi$};

\fill[pointblue] (-.18,-1.32) circle[radius=1.5pt];
\node[text=pointblue,anchor=west,inner sep=0pt,xshift=3pt]
  at (-.18,-1.32) {$x$};
\fill[pointblue] (3.80,.05) circle[radius=1.5pt];
\node[text=pointblue] at (3.86,.50) {$\varphi(x)$};

\end{tikzpicture}


%% file: golden.tex
\usetikzlibrary{patterns,patterns.meta,calc}

\definecolor{segmentblue}{RGB}{23,73,179}
\definecolor{pointred}{RGB}{239,58,45}
\definecolor{arrowgray}{gray}{0.588}


\begin{tikzpicture}
\draw[very thick] (-2,-2) rectangle (2,2);
\begin{scope}
\clip (-2,-2) rectangle (2,2);
\draw[thick, blue, domain=-3:3] plot ({0.851*\x}, {0.526*\x});
\draw[thick, blue, domain=-3:0,->] plot ({0.851*\x}, {0.526*\x});
\draw[thick, blue, domain=-3:3] plot ({0.5+0.851*\x}, {0.526*\x});
\draw[thick, blue, domain=-3:0,->] plot ({0.5+0.851*\x}, {0.526*\x});
\draw[thick, blue, domain=-5:3] plot ({1+0.851*\x}, {0.526*\x});
\draw[thick, blue, domain=-5:0,->] plot ({1+0.851*\x}, {0.526*\x});
\draw[thick, blue, domain=-5:3] plot ({1.5+0.851*\x}, {0.526*\x});
\draw[thick, blue, domain=-5:0,->] plot ({1.5+0.851*\x}, {0.526*\x});
\draw[thick, blue, domain=-5:3] plot ({2+0.851*\x}, {0.526*\x});
\draw[thick, blue, domain=-5:0,->] plot ({2+0.851*\x}, {0.526*\x});
\draw[thick, blue, domain=-5:3] plot ({2.5+0.851*\x}, {0.526*\x});
\draw[thick, blue, domain=-5:3] plot ({3+0.851*\x}, {0.526*\x});
\draw[thick, blue, domain=-5:3] plot ({3.5+0.851*\x}, {0.526*\x});
\draw[thick, blue, domain=-5:3] plot ({4+0.851*\x}, {0.526*\x});
\draw[thick, blue, domain=-5:3] plot ({4.5+0.851*\x}, {0.526*\x});
\draw[thick, blue, domain=-5:3] plot ({5+0.851*\x}, {0.526*\x});
\draw[thick, blue, domain=-3:3] plot ({-0.5+0.851*\x}, {0.526*\x});
\draw[thick, blue, domain=-3:0,->] plot ({-0.5+0.851*\x}, {0.526*\x});
\draw[thick, blue, domain=-5:5] plot ({-1+0.851*\x}, {0.526*\x});
\draw[thick, blue, domain=-5:0,->] plot ({-1+0.851*\x}, {0.526*\x});
\draw[thick, blue, domain=-5:5] plot ({-1.5+0.851*\x}, {0.526*\x});
\draw[thick, blue, domain=-5:0,->] plot ({-1.5+0.851*\x}, {0.526*\x});
\draw[thick, blue, domain=-5:5] plot ({-2+0.851*\x}, {0.526*\x});
\draw[thick, blue, domain=-5:5] plot ({-2.5+0.851*\x}, {0.526*\x});
\draw[thick, blue, domain=-5:5] plot ({-3+0.851*\x}, {0.526*\x});
\draw[thick, blue, domain=-5:5] plot ({-3.5+0.851*\x}, {0.526*\x});
\draw[thick, blue, domain=-5:5] plot ({-4+0.851*\x}, {0.526*\x});
\draw[thick, blue, domain=-5:5] plot ({-4.5+0.851*\x}, {0.526*\x});
\draw[thick, blue, domain=-5:5] plot ({-5+0.851*\x}, {0.526*\x});
\draw[thick, red, domain=-3:3] plot ({0.526*\x}, {-0.851*\x});
\draw[thick, red, domain=-3:0.5,->] plot ({0.526*\x}, {-0.851*\x});
\draw[thick, red, domain=-5:3] plot ({1+0.526*\x}, {-0.851*\x});
\draw[thick, red, domain=-5:1.5,->] plot ({1+0.526*\x}, {-0.851*\x});
\draw[thick, red, domain=-5:3] plot ({2+0.526*\x}, {-0.851*\x});
\draw[thick, red, domain=-5:-1.9,->] plot ({2+0.526*\x}, {-0.851*\x});
\draw[thick, red, domain=-5:3] plot ({3+0.526*\x}, {-0.851*\x});
\draw[thick, red, domain=-5:5] plot ({-1+0.526*\x}, {-0.851*\x});
\draw[thick, red, domain=-5:-0.6,->] plot ({-1+0.526*\x}, {-0.851*\x});
\draw[thick, red, domain=-5:5] plot ({-2+0.526*\x}, {-0.851*\x});
\draw[thick, red, domain=-5:1.5,->] plot ({-2+0.526*\x}, {-0.851*\x});
\draw[thick, red, domain=-5:5] plot ({-3+0.526*\x}, {-0.851*\x});
\end{scope}
\end{tikzpicture}


%% file: tetrahedron_face_gluings.tex
\usetikzlibrary{patterns,patterns.meta,calc}

\definecolor{regionA}{RGB}{167,239,197}
\definecolor{regionB}{RGB}{221,213,255}
\definecolor{regionC}{RGB}{252,213,148}
\definecolor{regionD}{RGB}{210,210,210}
\definecolor{vertexRed}{RGB}{237,54,36}


\begin{tikzpicture}[
  line cap=round, line join=round,
  outline/.style={line width=.95pt},
  connector/.style={line width=.55pt},
  hidden/.style={dash pattern=on 0pt off 1.45pt},
  seam/.style={draw=black!24,line width=.18pt},
  region/.style={font=\large,inner sep=0pt},
  vertex label/.style={text=vertexRed,font=\small,inner sep=2pt},
  flow/.style={line width=.9pt,-{Straight Barb[length=4pt,width=4.3pt]}}
]

\coordinate (Fsw) at (0,0);
\coordinate (Fse) at (4,0);
\coordinate (Fne) at (4,4);
\coordinate (Fnw) at (0,4);
\coordinate (Rsw) at ({7/3},{16/3});
\coordinate (Rse) at ({17/3},{16/3});
\coordinate (Rne) at ({17/3},{26/3});
\coordinate (Rnw) at ({7/3},{26/3});

\coordinate (Fs) at ($(Fsw)!.5!(Fse)$);
\coordinate (Fn) at ($(Fnw)!.5!(Fne)$);
\coordinate (Rw) at ($(Rsw)!.5!(Rnw)$);
\coordinate (Re) at ($(Rse)!.5!(Rne)$);

\fill[regionB] (Fsw) rectangle (Fne);
\fill[regionA] (Fnw)--(Fsw)--(Fs)--cycle;
\fill[regionC] (Fnw)--(Fn)--(Fse)--cycle;
\fill[regionD] (Fn)--(Fne)--(Fse)--cycle;
\draw[seam] (Fs)--(Fnw)--(Fse)--(Fn);

\fill[regionD] (Rsw) rectangle (Rne);
\fill[regionB] (Rnw)--(Rne)--(Rw)--cycle;
\fill[regionA] (Rsw)--(Rne)--(Re)--cycle;
\fill[regionC] (Rsw)--(Re)--(Rse)--cycle;
\draw[seam] (Rw)--(Rne)--(Rsw)--(Re);

\coordinate (exit) at (intersection of Fsw--Rsw and Fnw--Fne);
\draw[connector,hidden,black!45] (Fsw)--(exit);
\draw[connector] (exit)--(Rsw) (Fnw)--(Rnw) (Fne)--(Rne) (Fse)--(Rse);
\draw[outline,line width=1.05pt] (Fsw) rectangle (Fne);
\draw[outline,line width=.75pt] (Rsw) rectangle (Rne);

\foreach \name/\pos in {A/{(.80,1.12)},B/{(1.86,1.30)},
                          C/{(1.88,3.00)},D/{(3.28,3.02)},
                          B/{(3.08,8.13)},D/{(3.28,7.02)},
                          A/{(4.64,7.12)},C/{(4.98,5.93)}}
  \node[region] at \pos {$\name$};

\begin{scope}[shift={(10,2)}]
  \coordinate (x0) at (0,2);
  \coordinate (x1) at (-2,0);
  \coordinate (x2) at (0,-2);
  \coordinate (x3) at (2,0);
  \coordinate (x01) at ($(x0)!.5!(x1)$);
  \coordinate (x23) at ($(x2)!.5!(x3)$);

  \fill[regionB] (x0)--(x1)--(x2)--cycle;
  \fill[regionA] (x01)--(x1)--(x2)--cycle;
  \fill[regionD] (x0)--(x2)--(x3)--cycle;
  \fill[regionC] (x0)--(x2)--(x23)--cycle;
  \draw[seam] (x01)--(x2) (x0)--(x23);
  \draw[outline] (x0)--(x1)--(x2)--(x3)--cycle (x0)--(x2);
  \draw[hidden,line width=.55pt] (x1)--(x3);
  \node[region] at (-1.00,-.37) {$A$};
  \node[region] at (-.40,.68)   {$B$};
  \node[region] at (.42,-.60)   {$C$};
  \node[region] at (1.16,-.34)  {$D$};
\end{scope}

\begin{scope}[shift={(11,7)}]
  \coordinate (y0) at (0,{5/3});
  \coordinate (y1) at ({-5/3},0);
  \coordinate (y2) at (0,{-5/3});
  \coordinate (y3) at ({5/3},0);
  \coordinate (yc) at (0,0);

  \fill[regionA] (y1)--(y2)--(yc)--cycle;
  \fill[regionB] (y0)--(y1)--(yc)--cycle;
  \fill[regionC] (y2)--(y3)--(yc)--cycle;
  \fill[regionD] (y3)--(y0)--(yc)--cycle;
  \draw[outline] (y0)--(y1)--(y2)--(y3)--cycle (y0)--(y2);
  \draw[hidden,line width=.55pt] (y1)--(y3);
  \node[region] at (-.55,.55)  {$B$};
  \node[region] at (-.55,-.53) {$A$};
  \node[region] at (.52,.55)   {$D$};
  \node[region] at (.52,-.53)  {$C$};
\end{scope}

\foreach \v in {Fsw,Fse,Fne,Fnw,Rsw,Rse,Rne,Rnw,x0,x1,x2,x3,y0,y1,y2,y3}
  \fill[vertexRed] (\v) circle[radius=1.45pt];
\foreach \letter in {x,y}
  \foreach \i/\side in {0/above,1/left,2/below,3/right}
    \node[vertex label,\side=1pt] at (\letter\i) {$\letter_{\i}$};

\draw[flow] (4.14,2.22)
  .. controls (4.94,2.43) and (5.50,2.87) .. (6.12,3.67)
  .. controls (7.03,4.82) and (7.12,6.45) .. (5.83,7.00);
\node[region] at (6.84,4.58) {$\varphi$};
\draw[flow] (9.13,3.80)
  .. controls (8.88,4.65) and (9.29,5.26) .. (9.93,5.85);

\foreach \h/\from/\dest/\ink in {
  4.62/012/021/black,4.28/023/320/black,
  3.94/013/321/black!42,3.60/123/310/black!42}
  \node[anchor=west,inner sep=0pt,font=\footnotesize,text=\ink]
    at (11.18,\h) {$(\from)\to(\dest)$};

\end{tikzpicture}


%% file: thick_thin_parts.tex
\usetikzlibrary{patterns,patterns.meta,calc}

\definecolor{thinred}{RGB}{237,54,36}
\definecolor{thickblue}{RGB}{23,73,179}

\newcommand{\torussection}[6][1]{%
  \begin{scope}[shift={(#2,#3)},rotate=#4]
    \draw[hidden section]
      ({-0.8660254*#5},{0.5*#6})
      arc[start angle=150,end angle=30,x radius=#5,y radius=#6];
    \draw[section]
      (-#5,0)
      arc[start angle=180,end angle=360,x radius=#5,y radius=#6];
    \begin{scope}[scale=#1]
      \draw[section,line width=0.65pt]
        ({-0.31*#5},{0.16*#6})
        .. controls ({-0.12*#5},{-0.50*#6})
                and ({ 0.32*#5},{-0.50*#6})
        .. ({0.32*#5},{0.28*#6})
        coordinate[pos=0.20] (holeleft)
        coordinate[pos=0.70] (holeright);
      \draw[section,line width=0.65pt]
        (holeleft)
        .. controls ({-0.09*#5},{0.32*#6})
                and ({ 0.22*#5},{0.32*#6})
        .. (holeright);
    \end{scope}
  \end{scope}%
}


\begin{tikzpicture}[
    x=1cm,y=1cm,
    line cap=round,line join=round,
    boundary/.style={black,line width=1.15pt},
    section/.style={thinred,line width=0.9pt},
    hidden section/.style={
      thinred,line width=0.65pt,
      dash pattern=on 1.5pt off 2pt
    },
    cusp arrow/.style={
      thinred,line width=0.9pt,
      -{Straight Barb[length=4pt,width=4.6pt]}
    }
]

\draw[boundary]
  (-0.0010,1.8708)
  .. controls (1.7857,2.1699) and (3.7410,3.6388)
  .. (4.0600,5.5080);

\draw[boundary]
  (4.1940,5.4680)
  .. controls (4.0684,4.9658) and (4.1275,4.2994)
  .. (4.2983,3.8140)
  .. controls (4.5787,3.0174) and (5.3493,2.7714)
  .. (5.3493,1.7376)
  .. controls (5.3493,0.7018) and (4.1500,0.0109)
  .. (3.2269,0.0109)
  .. controls (1.7919,0.0109) and (1.6914,1.7180)
  .. (0.1000,1.7180);

\torussection{3.83419}{3.97178}{-3.71899}{0.42310}{0.13000}
\torussection{3.95480}{4.58452}{-5.71059}{0.18668}{0.06500}

\torussection[-1]{1.58526}{1.77509}{83.72270}{0.69560}{0.24000}
\torussection[-1]{0.81000}{1.83167}{90}{0.25066}{0.08500}

\node[thinred,font=\large] at (1.95,3.94) {thin parts};
\draw[cusp arrow]
  (2.30,4.28)
  .. controls (2.60,4.65) and (3.12,4.79)
  .. (3.48,4.76);
\draw[cusp arrow]
  (1.40,3.53)
  .. controls (1.10,3.20) and (0.96,2.77)
  .. (0.94,2.41);

\node[thinred,anchor=west,font=\normalsize,inner sep=0pt]
  at (4.57,4.14) {$T^{n-1}\times[0,\infty)$};

\node[thickblue,align=center]
  at (3.48,1.98) {topology in\\the thick part};

\end{tikzpicture}


%% file: semicircle_gluing_diagram_final.tex
\usetikzlibrary{patterns,patterns.meta,calc}

\definecolor{markblue}{RGB}{28,78,181}
\definecolor{markred}{RGB}{242,61,43}
\definecolor{markpurple}{RGB}{171,0,211}
\definecolor{markorange}{RGB}{255,147,0}
\definecolor{markgreen}{RGB}{78,181,61}


\begin{tikzpicture}[
  line cap=round,
  line join=round,
  >={Stealth[length=4.4pt,width=5.2pt]},
  boundary/.style={draw=black,line width=.72pt},
  gluearrow/.style={<->,line width=1.15pt},
  tick/.style={line width=1.15pt},
]

\def\R{1.62}
\pgfmathsetmacro{\T}{0.55*\R}
\def\S{2.05}
\def\Tick{0.105}

\newcommand{\bluedot}[1]{\fill[markblue] #1 circle[radius=2.15pt];}


\begin{scope}[shift={(-12.70,-0.85)}]
  \draw[boundary] (-\R,0) -- (\R,0);
  \draw[boundary] (-\R,0)
    arc[start angle=180,end angle=0,radius=\R];

  \draw[markred,tick] (-\T,-\Tick) -- (-\T,\Tick);
  \draw[markred,tick] ( \T,-\Tick) -- ( \T,\Tick);
  \bluedot{(0,0)}

  \draw[markred,gluearrow]
    (-\T,-.22)
      .. controls (-.72,-.72) and (.72,-.72) ..
    ( \T,-.22);
  \node[font=\large] at (0,-.94) {$k=1$};
\end{scope}

\begin{scope}[shift={(-10,-6)}]
\draw[-{Stealth[length=5pt,width=6pt]},line width=1.05pt]
  (-.55,5.72) -- (.70,5.72);

\coordinate (apex) at (2.55,7.02);
\coordinate (baseL) at (1.68,5.18);
\coordinate (baseR) at (3.42,5.18);
\draw[boundary] (apex) -- (baseL);
\draw[boundary] (apex) -- (baseR);
\draw[boundary,densely dotted]
  (baseL) arc[start angle=180,end angle=0,x radius=.87,y radius=.20];
\draw[draw=black,line width=1.08pt]
  (baseL) arc[start angle=180,end angle=360,x radius=.87,y radius=.20];
\bluedot{(apex)}
\end{scope}


\begin{scope}[shift={(0,\S)}]
  \draw[boundary] (-\R,0) -- (\R,0);
  \draw[boundary] (-\R,0)
    arc[start angle=180,end angle=0,radius=\R];
\end{scope}

\begin{scope}[shift={(0,-\S)}]
  \draw[boundary] (-\R,0) -- (\R,0);
  \draw[boundary] (-\R,0)
    arc[start angle=180,end angle=360,radius=\R];
\end{scope}

\begin{scope}[shift={(-\S,0)}]
  \draw[boundary] (0,-\R) -- (0,\R);
  \draw[boundary] (0,\R)
    arc[start angle=90,end angle=270,radius=\R];
\end{scope}

\begin{scope}[shift={(\S,0)}]
  \draw[boundary] (0,\R) -- (0,-\R);
  \draw[boundary] (0,\R)
    arc[start angle=90,end angle=-90,radius=\R];
\end{scope}

\bluedot{(0,\S)}
\bluedot{(0,-\S)}
\bluedot{(-\S,0)}
\bluedot{(\S,0)}

\draw[markpurple,tick]
  (-\T,\S-\Tick) -- (-\T,\S+\Tick);
\draw[markorange,tick]
  ( \T,\S-\Tick) -- ( \T,\S+\Tick);

\draw[markpurple,tick]
  (-\S-\Tick, \T) -- (-\S+\Tick, \T);
\draw[markred,tick]
  (-\S-\Tick,-\T) -- (-\S+\Tick,-\T);

\draw[markorange,tick]
  (\S-\Tick, \T) -- (\S+\Tick, \T);
\draw[markgreen,tick]
  (\S-\Tick,-\T) -- (\S+\Tick,-\T);

\draw[markred,tick]
  (-\T,-\S-\Tick) -- (-\T,-\S+\Tick);
\draw[markgreen,tick]
  ( \T,-\S-\Tick) -- ( \T,-\S+\Tick);

\draw[markpurple,gluearrow]
  (-\S+.16,\T)
    .. controls (-1.40,\T) and (-\T,1.40) ..
  (-\T,\S-.16);

\draw[markorange,gluearrow]
  (\T,\S-.16)
    .. controls (\T,1.40) and (1.40,\T) ..
  (\S-.16,\T);

\draw[markred,gluearrow]
  (-\S+.16,-\T)
    .. controls (-1.40,-\T) and (-\T,-1.40) ..
  (-\T,-\S+.16);

\draw[markgreen,gluearrow]
  (\T,-\S+.16)
    .. controls (\T,-1.40) and (1.40,-\T) ..
  (\S-.16,-\T);

\node[font=\Large] at (0,0) {$k=4$};

\end{tikzpicture}


%% file: surface_literal_v13.tex
\usetikzlibrary{patterns,patterns.meta,calc,decorations.markings}

\definecolor{folblue}{RGB}{23,73,179}
\definecolor{folgreen}{RGB}{96,186,70}


\begin{tikzpicture}[
  x=0.013cm,
  y=-0.013cm,
  line cap=round,
  line join=round
]

\draw[line width=1.25pt]
  (52,156)
  .. controls (57,116) and (82,79) .. (122,72)
  .. controls (156,67) and (196,77) .. (233,85)
  .. controls (258,90) and (280,97) .. (303,94)
  .. controls (338,90) and (372,62) .. (410,53)
  .. controls (449,44) and (495,47) .. (531,65)
  .. controls (566,86) and (591,123) .. (592,159)
  .. controls (593,193) and (575,223) .. (544,241)
  .. controls (511,259) and (468,261) .. (427,255)
  .. controls (391,250) and (357,243) .. (329,244)
  .. controls (303,245) and (283,255) .. (260,267)
  .. controls (226,285) and (190,301) .. (148,301)
  .. controls (110,301) and (80,285) .. (62,259)
  .. controls (47,238) and (43,195) .. (52,156)
  -- cycle;


\begin{scope}[shift={(0,-14)}]
\draw[line width=1.03pt]
  (144,221)
  .. controls (143,227) and (150,231) .. (159,232)
  .. controls (173,233) and (188,228) .. (197,219)
  .. controls (201,214) and (203,206) .. (202,200);

\draw[line width=.82pt]
  (159,232)
  .. controls (169,220) and (184,211) .. (193,214)
  .. controls (197,215) and (198,217) .. (197,219);
\end{scope}

\draw[line width=1.03pt]
  (444,173)
  .. controls (443,181) and (449,187) .. (458,190)
  .. controls (471,193) and (486,191) .. (499,184)
  .. controls (503,181) and (506,177) .. (507,173);

\draw[line width=.82pt]
  (458,190)
  .. controls (467,177) and (482,169) .. (492,173)
  .. controls (497,175) and (499,179) .. (499,184);

\begin{scope}[shift={(0,-28)}]

\begin{scope}[draw=folblue,line width=.84pt]

\draw plot[smooth,tension=.67] coordinates {
  (289,168) (294,181) (294,196) (291,206)
  (288,214) (281,226) (276,232)
};
\draw plot[smooth,tension=.67] coordinates {
  (303,168) (306,183) (305,199) (297,216)
  (286,234) (280,240)
};

\draw plot[smooth,tension=.64] coordinates {
  (326,164) (326,176) (328,186) (337,188)
  (348,184) (359,179)
};
\draw plot[smooth,tension=.64] coordinates {
  (337,158) (337,168) (339,175) (348,175)
  (358,171) (366,168)
};

\draw plot[smooth,tension=.68] coordinates {
  (307,242) (310,236) (315,227) (332,215)
  (346,208) (366,201) (375,199)
};
\draw plot[smooth,tension=.68] coordinates {
  (316,244) (323,234) (340,221) (352,216)
  (369,211) (379,210)
};

\draw plot[smooth,tension=.70] coordinates {
  (317,209) (316,198) (316,182) (316,169) (316,162)
};
\draw (316,162) -- (311,170);
\draw (316,162) -- (321,169);

\draw plot[smooth,tension=.70] coordinates {
  (317,209) (328,204) (344,198) (358,191) (372,187)
};
\draw (372,187) -- (363,185);
\draw (372,187) -- (367,195);

\draw plot[smooth,tension=.70] coordinates {
  (317,209) (308,221) (302,229) (294,238) (286,244)
};
\draw (286,244) -- (291,236);
\draw (286,244) -- (296,244);

\end{scope}

\begin{scope}[draw=folgreen,line width=.84pt]

\draw plot[smooth,tension=.66] coordinates {
  (283,170) (292,175) (305,176) (317,175)
  (326,170) (334,162)
};
\draw plot[smooth,tension=.66] coordinates {
  (280,180) (290,188) (301,192) (313,192)
  (325,185) (336,172) (345,160)
};

\draw plot[smooth,tension=.66] coordinates {
  (366,162) (357,169) (348,181) (341,193)
  (338,204) (341,215) (350,222) (360,227)
};
\draw plot[smooth,tension=.66] coordinates {
  (382,165) (371,172) (361,181) (354,192)
  (353,203) (357,214) (364,220) (371,223)
};

\draw plot[smooth,tension=.67] coordinates {
  (272,206) (283,206) (295,209) (307,215)
  (319,222) (328,229) (335,235)
};
\draw plot[smooth,tension=.67] coordinates {
  (273,217) (283,216) (295,220) (307,227)
  (315,234) (319,240)
};


\draw[
  postaction={decorate},
  decoration={markings,
    mark=at position .22 with
      {\arrow{Stealth[length=4.1pt,width=4.8pt]}}
  }
]
  (270,192)
  .. controls (281,194) and (304,204) ..
  (317,209);

\draw[
  postaction={decorate},
  decoration={markings,
    mark=at position .22 with
      {\arrow{Stealth[length=4.1pt,width=4.8pt]}}
  }
]
  (360,157)
  .. controls (350,164) and (327,194) ..
  (317,209);

\draw[
  postaction={decorate},
  decoration={markings,
    mark=at position .22 with
      {\arrow{Stealth[length=4.1pt,width=4.8pt]}}
  }
]
  (349,234)
  .. controls (343,230) and (326,218) ..
  (317,209);

\end{scope}

\fill[red!85!black] (317,209) circle[radius=4.2];

\node[folgreen,anchor=west,font=\footnotesize]
  at (381,147) {$\mathcal{F}^{s}$};
\node[folblue,anchor=west,font=\footnotesize]
  at (379,214) {$\mathcal{F}^{u}$};

\end{scope}

\end{tikzpicture}


%% file: reflect.tex

\definecolor{ascending}{RGB}{237,54,36}
\definecolor{descending}{RGB}{23,73,179}


\begin{tikzpicture}
\draw[thick, red] (3,0) -- (-3,0);
\draw[thick, red] (0,3) -- (0,-3);
\draw[thick, red] (-3,0) arc (270:360:3cm);
\draw[thick, red] (3,0) arc (270:180:3cm);
\draw[thick, red] (3,0) arc (90:180:3cm);
\draw[thick, red] (3,0) arc (270:180:1.5cm);
\draw[thick, red] (0,3) arc (180:270:1.5cm);
\draw[very thick] (0,0) circle (3cm);
\node at (0.55,0.4) {$P^2$};
\node at (-0.65,0.4) {$r_1(P^2)$};
\node at (0.65,-0.35) {$r_2(P^2)$};
\node at (1.05,1.3) {\tiny{$r_3(P^2)$}};
\draw[fill=black] (-2,-4) circle (0.075cm) node [yshift=10] {$r_1$};
\draw[fill=black] (0,-4) circle (0.075cm) node [yshift=10] {$r_2$};
\draw[very thick] (-2,-4) -- (0,-4);
\draw[fill=black] (2,-4) circle (0.075cm) node [yshift=10] {$r_3$};
\end{tikzpicture}


%% file: ascending_descending_links.tex

\definecolor{ascending}{RGB}{237,54,36}
\definecolor{descending}{RGB}{23,73,179}

\begin{tikzpicture}[
  x=1cm, y=1cm, line width=.8pt, line cap=round, line join=round,
  hidden/.style={dash pattern=on 0pt off 1.6pt},
  link dashes/.style={line cap=butt,dash pattern=on 1.5pt off .8pt},
  label text/.style={font=\footnotesize,inner sep=0pt}
]

\coordinate (v)         at (0,0);
\coordinate (west)      at (-4,0);
\coordinate (east)      at ( 4,0);
\coordinate (sideL)     at (-3.5,2.5);
\coordinate (sideR)     at ( 3.5,2.5);
\coordinate (topL)      at (-2.933,4);
\coordinate (topR)      at ( 3,4);
\coordinate (innerL)    at (-1,4);
\coordinate (innerR)    at ( 1,4);
\coordinate (north)     at (0,4.5);
\coordinate (lowerL)    at (-3,-3);
\coordinate (lowerR)    at ( 3,-3);
\coordinate (south)     at (0,-4.5);

\coordinate (a) at ($(v)!2/7!(sideL)$);
\coordinate (b) at ($(v)!.25!(innerL)$);
\coordinate (c) at ($(v)!.25!(innerR)$);
\coordinate (d) at ($(v)!2/7!(sideR)$);
\coordinate (p) at ($(v)!1/2.933!(topL)$);
\coordinate (q) at ($(v)!1/3!(north)$);
\coordinate (r) at ($(v)!.375!(topR)$);

\coordinate (blueL)   at ($(v)!1/6!(lowerL)$);
\coordinate (blueR)   at ($(v)!1/6!(lowerR)$);
\coordinate (blueTip) at ($(v)!2/9!(south)$);

\fill[ascending!42]  (a)--(b)--(c)--(d)--(r)--(q)--(p)--cycle;
\fill[descending!42] (blueL)--(blueR)--(blueTip)--cycle;

\draw[hidden] (sideL)--(lowerL)--(lowerR)--(sideR);
\foreach \u in {topL,north,topR}
  \draw[hidden] (v)--(\u);

\draw (west)--(sideL)--(topL)--(north)--(topR)--(sideR)--
      (east)--(lowerR)--(south)--(lowerL)--cycle;
\draw (topL)--(innerL)--(innerR)--(topR);
\draw (sideL)--(innerL)--(north)--(innerR)--(sideR);
\draw (west)--(v)--(east);
\foreach \u in {sideL,innerL,innerR,sideR,lowerL,south,lowerR}
  \draw (v)--(\u);

\draw[ascending] (a)--(b)--(c)--(d);
\draw[ascending,link dashes] (a)--(p)--(q)--(r)--(d);
\draw[ascending,link dashes] (p)--(b)--(q)--(c)--(r);

\draw[descending] (blueL)--(blueTip)--(blueR);
\draw[descending,link dashes] (blueL)--(blueR);

\node[label text] at (-.48,.16) {$v$};
\node[label text,ascending,anchor=west] at (1.26,.55)
  {$\mathrm{Link}_{\uparrow}(v)$};
\node[label text,descending,anchor=north west] at (.09,-1.26)
  {$\mathrm{Link}_{\downarrow}(v)$};

\end{tikzpicture}


%% file: torus_quotient_diagram.tex
\usetikzlibrary{patterns,patterns.meta,calc}

\definecolor{regionred}{RGB}{237,54,36}
\definecolor{pointgreen}{RGB}{96,186,70}

\newcommand{\redhandle}[5]{%
  \begin{scope}[shift={(#1,#2)},rotate=#3]
    \draw[region]
      ({-#4},{0.2*#5})
      .. controls ({-0.38*#4},{-#5}) and ({#4},{-#5})
      .. ({#4},{0.4*#5})
      coordinate[pos=0.20] (handleleft)
      coordinate[pos=0.70] (handleright);
    \draw[region]
      (handleleft)
      .. controls ({-0.29*#4},{0.6*#5}) and ({0.70*#4},{0.6*#5})
      .. (handleright);
  \end{scope}%
}

\newcommand{\greencross}[1]{%
  \begin{scope}[shift={(#1)}]
    \draw[marked] (-0.065,-0.065) -- (0.065,0.065);
    \draw[marked] (-0.065,0.065) -- (0.065,-0.065);
  \end{scope}%
}


\begin{tikzpicture}[
    x=1cm,y=1cm,
    line cap=round,line join=round,
    boundary/.style={black,line width=1.15pt},
    region/.style={regionred,line width=1.0pt},
    marked/.style={pointgreen,line width=0.9pt},
    map arrow/.style={
      black,line width=1.0pt,
      -{Straight Barb[length=4.5pt,width=5.2pt]}
    }
]

\draw[boundary]
  (6.67800,7.73100)
  .. controls (6.92393,8.97720) and (4.86850,9.28141) .. (3.99488,9.28141)
  .. controls (3.03068,9.28141) and (1.18915,8.93544) .. (1.18915,7.61834)
  .. controls (1.18915,6.48751) and (3.28203,6.39097) .. (4.08530,6.39097)
  .. controls (5.03110,6.39097) and (6.45744,6.61335) .. (6.67800,7.73100) -- cycle;

\draw[boundary]
  (6.38100,2.96100)
  .. controls (6.49223,4.07335) and (5.07271,4.66768) .. (4.11152,4.66768)
  .. controls (2.93338,4.66768) and (2.27517,3.84969) .. (2.27517,2.70454)
  .. controls (2.27517,1.76147) and (3.16019,0.76594) .. (4.09808,0.76594)
  .. controls (5.24858,0.76594) and (6.26871,1.83813) .. (6.38100,2.96100) -- cycle;

\draw[boundary]
  (13.88352,3.25491)
  .. controls (14.10649,4.00370) and (13.61278,5.03402) .. (12.74894,5.03402)
  .. controls (11.55506,5.03402) and (11.56683,4.06101) .. (10.89217,4.06101)
  .. controls (10.29230,4.06101) and (9.60781,4.33746) .. (9.60781,3.32465)
  .. controls (9.60781,2.27794) and (10.66715,2.08750) .. (10.66715,1.60369)
  .. controls (10.66715,1.38577) and (10.59369,1.18381) .. (10.59369,0.96046)
  .. controls (10.59369,0.46598) and (11.05639,0.11477) .. (11.52339,0.11477)
  .. controls (12.35895,0.11477) and (12.53613,0.93628) .. (12.78160,1.46558)
  .. controls (13.23174,2.43620) and (13.61000,2.33634) .. (13.88352,3.25491) -- cycle;

\draw[black,line width=0.9pt]
  (3.63600,7.83600)
  .. controls (3.61800,7.74000) and (3.81000,7.65900) .. (3.94500,7.65900)
  coordinate[pos=0.70] (blackhandleleft)
  .. controls (4.11000,7.65900) and (4.26000,7.70100) .. (4.30200,7.84500)
  coordinate[pos=0.58] (redfrontstart)
  coordinate[pos=1] (redbackstart);
\draw[black,line width=0.9pt]
  (blackhandleleft)
  .. controls (3.82200,7.77600) and (4.06200,7.80300) .. (redfrontstart);

\draw[region,dash pattern=on 3pt off 3.2pt,dash phase=1.52182pt,line width=0.85pt]
  (redbackstart)
  .. controls (4.63005,8.10873) and (5.01597,8.19827) .. (5.41126,8.18486)
  .. controls (5.86689,8.16941) and (6.73326,8.01100) .. (6.67800,7.73100);
\draw[region]
  (redfrontstart)
  .. controls (4.62212,7.40557) and (5.20317,7.28450) .. (5.73250,7.35546)
  .. controls (6.07258,7.40104) and (6.62274,7.45100) .. (6.67800,7.73100);

\draw[region]
  (6.38100,2.96100)
  .. controls (6.38100,2.67000) and (5.63100,2.42700) .. (5.08500,2.42700)
  .. controls (4.56000,2.42700) and (4.22100,2.49000) .. (4.22100,2.76600)
  .. controls (4.22100,3.14100) and (5.07600,3.35400) .. (5.64000,3.35400)
  .. controls (5.97900,3.35400) and (6.38100,3.17700) .. (6.38100,2.96100) -- cycle;
\draw[region]
  (13.88352,3.25491)
  .. controls (13.88352,2.96391) and (13.13352,2.72091) .. (12.58752,2.72091)
  .. controls (12.06252,2.72091) and (11.72352,2.78391) .. (11.72352,3.05991)
  .. controls (11.72352,3.43491) and (12.57852,3.64791) .. (13.14252,3.64791)
  .. controls (13.48152,3.64791) and (13.88352,3.47091) .. (13.88352,3.25491) -- cycle;

\redhandle{5.38500}{7.76100}{4}{0.22200}{0.08100}
\redhandle{5.23800}{2.85900}{10}{0.24000}{0.08400}
\redhandle{12.74052}{3.15291}{10}{0.24000}{0.08400}

\coordinate (p1) at (4.75170,7.43931);
\coordinate (p2) at (5.92446,7.38071);
\coordinate (p3) at (4.91150,8.13964);
\coordinate (p4) at (5.41481,8.18474);
\coordinate (p5) at (6.01622,8.11049);
\coordinate (a1) at (4.78115,2.43666);
\coordinate (b1) at (12.28367,2.73057);
\coordinate (a2) at (5.43169,2.45494);
\coordinate (b2) at (12.93421,2.74885);
\coordinate (a3) at (4.73331,3.20561);
\coordinate (b3) at (12.23583,3.49952);
\coordinate (a4) at (5.31940,3.33425);
\coordinate (b4) at (12.82192,3.62816);
\coordinate (a5) at (5.82703,3.33750);
\coordinate (b5) at (13.32955,3.63141);
\foreach \p in {p1,p2,p3,p4,p5,a1,a2,a3,a4,a5,b1,b2,b3,b4,b5}
  \greencross{\p};
\foreach \i in {1,2}
  \node[pointgreen,below=4pt,inner sep=1pt] at (p\i) {$\protect\wt{p}_{\i}$};
\foreach \i in {3,4,5}
  \node[pointgreen,above=6pt,inner sep=1pt] at (p\i) {$\protect\wt{p}_{\i}$};

\node[font=\large] at (0.42000,7.62000) {$T$};
\node[font=\large,anchor=east] at (1.68000,2.82000) {$\mathcal{O}\simeq S^4$};
\node[font=\large] at (10.50000,2.94000) {$W_3$};
\draw[map arrow] (3.87000,5.99100) -- (3.87000,5.16000) node[midway,right=7pt,font=\large] {$D_{10}$};
\draw[map arrow] (8.88000,3.04500) -- (6.93000,3.04500) node[midway,above=6pt,font=\large] {$3$-to-$1$};
\end{tikzpicture}


%% file: triangular_lattice.tex
\usetikzlibrary{patterns,patterns.meta,calc}

\definecolor{latticeblue}{RGB}{23,73,179}
\definecolor{diskred}{RGB}{237,54,36}


\begin{tikzpicture}[
    x=1cm,y=1cm,
    line cap=round,
    lattice/.style={latticeblue,line width=1.35pt},
    marked point/.style={fill=diskred,fill opacity=0.42,draw=none}
]

\pgfmathsetmacro{\columnstep}{sqrt(3)/2}
\def\diskradius{0.23}
\def\overhang{0.65}

\foreach \i in {-2,-1,0,1,2} {
  \pgfmathtruncatemacro{\lastrow}{4-abs(\i)}
  \pgfmathsetmacro{\bottomrow}{-2+abs(\i)/2}
  \foreach \j in {0,...,\lastrow} {
    \path[marked point]
      ({\i*\columnstep},{\bottomrow+\j})
      circle[radius=\diskradius];
  }
}

\foreach \angle in {0,60,120} {
  \begin{scope}[rotate=\angle]
    \foreach \i in {-2,-1,0,1,2} {
      \pgfmathsetmacro{\halfheight}{2-abs(\i)/2}
      \draw[lattice]
        ({\i*\columnstep},{-\halfheight-\overhang})
        -- ({\i*\columnstep},{\halfheight+\overhang});
    }
  \end{scope}
}

\end{tikzpicture}


%% file: cusp_fiber_map_revised.tex
\usetikzlibrary{patterns,patterns.meta,calc}

\definecolor{fibergreen}{RGB}{96,186,70}
\definecolor{cuspred}{RGB}{237,54,36}
\definecolor{mapgray}{gray}{0.588}

\newcommand{\surfacehandle}[6][fiber]{%
  \begin{scope}[shift={(#2,#3)},rotate=#4]
    \draw[#1]
      ({-#5},{0.2*#6})
      .. controls ({-0.38*#5},{-#6}) and ({#5},{-#6})
      .. ({#5},{0.4*#6})
      coordinate[pos=0.20] (handleleft)
      coordinate[pos=0.70] (handleright);
    \draw[#1]
      (handleleft)
      .. controls ({-0.29*#5},{0.6*#6}) and ({0.70*#5},{0.6*#6})
      .. (handleright);
  \end{scope}%
}


\begin{tikzpicture}[
    x=1cm,y=1cm,
    line cap=round,line join=round,
    boundary/.style={black,line width=1.15pt},
    fiber/.style={fibergreen,line width=1.0pt},
    cusp/.style={cuspred,line width=1.05pt},
    map arrow/.style={
      mapgray,line width=0.9pt,
      -{Straight Barb[length=4pt,width=4.6pt]}
    }
]

\draw[boundary]
  (1.8800,7.6940)
  .. controls (1.7791,6.0127) and (2.9472,5.7228) .. (2.9472,4.6386)
  .. controls (2.9472,3.7588) and (2.0632,3.3804) .. (1.3002,3.3804)
  .. controls (0.5378,3.3804) and (0.0556,3.8625) .. (0.0556,4.6146)
  .. controls (0.0556,5.6703) and (1.5174,5.7378) .. (1.7500,7.6760);

\draw[fiber]
  (1.7588,7.1436)
  .. controls (1.7400,6.7594) and (1.5597,6.4544) .. (1.3302,6.1766)
  .. controls (1.0608,5.8506) and (0.7691,5.5621) .. (0.6096,5.1643)
  .. controls (0.4710,4.8188) and (0.4322,4.3908) .. (0.6034,4.0800)
  .. controls (0.7653,3.7861) and (1.1149,3.5970) .. (1.4635,3.5944)
  .. controls (1.8278,3.5916) and (2.1910,3.7925) .. (2.3806,4.0949)
  .. controls (2.5813,4.4151) and (2.5873,4.8491) .. (2.4628,5.2135)
  .. controls (2.3359,5.5854) and (2.0731,5.8848) .. (1.9239,6.2470)
  .. controls (1.8007,6.5461) and (1.7549,6.8880) .. (1.8057,7.2007);

\coordinate (rimCenter) at (3.495,2.275);
\begin{scope}[shift={(rimCenter)},rotate=6]
  \coordinate (rimLeft)         at (-0.26,0);
  \coordinate (leftRimControl)  at (-0.26,-0.12);
  \coordinate (rimRight)        at ( 0.26,0);
  \coordinate (rightRimControl) at ( 0.26,-0.13);
  \path (0,-0.125) ++(0,-1.8pt) coordinate (fiberTip);
  \path (fiberTip) ++(-112:0.09) coordinate (leftTipControl);
  \path (fiberTip) ++(-68:0.085) coordinate (rightTipControl);
\end{scope}

\draw[boundary,line cap=butt]
  (rimLeft)
  .. controls (leftRimControl) and (2.92,1.94) .. (2.70,1.75)
  .. controls (2.51,1.59) and (2.34,1.36) .. (2.31,1.15)
  .. controls (2.22,0.74) and (2.33,0.38) .. (2.64,0.02)
  .. controls (2.84,-0.22) and (3.17,-0.33) .. (3.52,-0.25)
  .. controls (3.89,-0.16) and (4.15,-0.04) .. (4.42,0.15)
  .. controls (4.72,0.36) and (4.87,0.49) .. (4.94,0.80)
  .. controls (5.03,1.10) and (4.93,1.26) .. (4.75,1.48)
  .. controls (4.56,1.70) and (4.22,1.81) .. (3.97,2.00)
  .. controls (3.86,2.07) and (rightRimControl) .. (rimRight);

\draw[fiber,line join=miter]
  (fiberTip)
  .. controls (leftTipControl) and (3.42440,1.94586) .. (3.37720,1.87793)
  .. controls (3.33000,1.81000) and (3.24000,1.75000) .. (3.11000,1.68167)
  .. controls (2.98000,1.61333) and (2.81000,1.53667) .. (2.70500,1.42167)
  .. controls (2.60000,1.30667) and (2.56000,1.15333) .. (2.57000,0.99167)
  .. controls (2.58000,0.83000) and (2.64000,0.66000) .. (2.74833,0.51083)
  .. controls (2.85667,0.36167) and (3.01333,0.23333) .. (3.16667,0.16667)
  .. controls (3.32000,0.10000) and (3.47000,0.09500) .. (3.62833,0.12417)
  .. controls (3.78667,0.15333) and (3.95333,0.21667) .. (4.11000,0.31500)
  .. controls (4.26667,0.41333) and (4.41333,0.54667) .. (4.49500,0.68333)
  .. controls (4.57667,0.82000) and (4.59333,0.96000) .. (4.55000,1.09000)
  .. controls (4.50667,1.22000) and (4.40333,1.34000) .. (4.28500,1.45667)
  .. controls (4.16667,1.57333) and (4.03333,1.68667) .. (3.92667,1.78000)
  .. controls (3.82000,1.87333) and (rightTipControl) .. (fiberTip)
  -- cycle;

\begin{scope}[shift={(rimCenter)},rotate=6]
  \draw[boundary,draw=cuspred] (0,0) ellipse [x radius=0.26,y radius=0.125];
\end{scope}

\surfacehandle{1.1680}{5.2280}{-35}{0.2320}{0.1080}
\surfacehandle{1.8000}{4.8520}{28}{0.2800}{0.1120}
\surfacehandle{3.1300}{1.2600}{34}{0.1840}{0.0800}
\surfacehandle{3.8200}{1.1700}{35}{0.2120}{0.0920}

\draw[cusp,dash pattern=on 1pt off 2pt,line width=0.7pt]
  (1.4200,6.4440)
  .. controls (1.5600,6.5080) and (1.8920,6.5200) .. (2.0320,6.4240);

\draw[fiber]
  (1.3800,6.3480)
  .. controls (1.2840,6.3480) and (1.2720,6.2080) .. (1.3280,6.1800)
  .. controls (1.4880,6.1000) and (1.8000,6.1200) .. (1.9600,6.2000)
  .. controls (2.0400,6.2400) and (1.9920,6.3520) .. (1.9600,6.3520);
\draw[fiber]
  (1.6080,6.3800)
  .. controls (1.6400,6.3880) and (1.7000,6.3880) .. (1.7240,6.3760);
\surfacehandle[cusp]{1.6600}{6.2720}{0}{0.1050}{0.0260}

\draw[cusp]
  (1.1233,6.1480)
  .. controls (1.4037,5.8440) and (1.9646,5.8440) .. (2.2450,6.1480);

\coordinate (basepoint) at (4.4676,5.3949);
\draw[black,line width=0.75pt] (5.2542,5.3949) ellipse[x radius=0.7866,y radius=1.3695];
\fill[fibergreen] (basepoint) circle[radius=1.7pt];
\node[fibergreen,anchor=west,inner sep=3pt] at (basepoint) {$p_0$};

\draw[map arrow]
  (3.2200,5.3080)
  .. controls (3.4800,5.3600) and (3.8400,5.3680) .. (4.1240,5.3560);
\node[mapgray,font=\Large] at (3.6400,5.7200) {$f$};
\draw[map arrow]
  (2.1800,3.1640)
  .. controls (2.3280,2.9360) and (2.4200,2.7800) .. (2.5600,2.6840);
\draw[map arrow]
  (4.3280,2.4320)
  .. controls (4.5880,2.8480) and (4.7560,3.2720) .. (4.9120,3.7680);

\node[fibergreen,font=\small] at (1.4400,4.1600) {$f^{-1}(p_0)$};
\end{tikzpicture}


%% file: curved_triangle_map.tex
\usetikzlibrary{patterns,patterns.meta,calc}

\definecolor{segmentblue}{RGB}{23,73,179}
\definecolor{pointred}{RGB}{239,58,45}
\definecolor{arrowgray}{gray}{0.588}


\begin{tikzpicture}[
    x=1cm, y=1cm,
    line cap=round, line join=round,
    boundary/.style={black, line width=0.9pt},
    connector/.style={segmentblue, line width=0.9pt},
    map arrow/.style={
      arrowgray, line width=0.9pt,
      -{Straight Barb[length=4pt,width=4.6pt]}
    }
]

\coordinate (L) at (0,0.1816);
\coordinate (T) at (1.5106,2.2824);
\coordinate (R) at (3.0212,0.1816);

\draw[boundary]
  (T) .. controls (1.4421,1.2083) and (0.9386,0.5080) .. (L);
\draw[boundary]
  (T) .. controls (1.5791,1.2083) and (2.0826,0.5080) .. (R)
  coordinate[pos=0.57914] (Q);
\draw[boundary]
  (L) .. controls (1.1686,0.4274) and (2.1757,0.4274) .. (R)
  coordinate[pos=0.51342] (P);

\draw[connector]
  (P) .. controls (1.9455,0.4629) and (2.0772,0.6051) .. (Q);

\coordinate (A) at (4.0966,0);
\coordinate (B) at (5.7156,2.4640);
\coordinate (C) at (7.3346,0);
\draw[boundary] (A) -- (B) -- (C) -- cycle;

\path (A) -- (C) coordinate[pos=0.69] (U);
\path (B) -- (C) coordinate[pos=0.69] (V);
\draw[connector] (U) -- (V);

\foreach \p in {P,Q,U,V}
  \fill[pointred] (\p) circle[radius=1.25pt];

\draw[map arrow, <-]
  (2.4463,1.1181)
  .. controls (3.0589,1.5794) and (3.7448,1.6530)
  .. (4.5038,1.3388);

\end{tikzpicture}
